%% file: napkin_paper_preprint.tex
\documentclass[11pt,a4paper]{article}

\usepackage[T1]{fontenc}
\usepackage[utf8]{inputenc}
\usepackage{lmodern}
\usepackage[margin=2.5cm]{geometry}
\usepackage{microtype}
\usepackage{amsmath}
\usepackage{amssymb}
\usepackage{amsthm}
\usepackage[authoryear,round]{natbib}
\usepackage{tikz}
\usetikzlibrary{arrows.meta}

\newtheorem{theorem}{Theorem}
\newtheorem{proposition}{Proposition}
\newtheorem{corollary}{Corollary}
\newtheorem{lemma}{Lemma}
\theoremstyle{definition}
\newtheorem{definition}{Definition}
\newtheorem{condition}{Condition}
\newtheorem{example}{Example}

\newenvironment{keywords}{\begin{quotation}\small\noindent\textbf{Keywords:}}{\end{quotation}}

\tikzset{
  causal/.style={x=1.45cm, y=1.15cm, every node/.style={inner sep=1.6pt}},
  dir/.style={-{Stealth[length=5pt,width=4.2pt]}, semithick},
  bid/.style={{Stealth[length=5pt,width=4.2pt]}-{Stealth[length=5pt,width=4.2pt]}, semithick, densely dashed}}

\newcommand{\captionwidth}{}

\newcommand{\indep}{\perp}
\newcommand{\doo}{\mathrm{do}}
\newcommand{\pa}{\mathrm{pa}}

\newcommand{\startsupplement}{%
  \clearpage
  \setcounter{section}{0}\renewcommand{\thesection}{S\arabic{section}}%
  \setcounter{equation}{0}\renewcommand{\theequation}{S\arabic{equation}}%
  \setcounter{figure}{0}\renewcommand{\thefigure}{S\arabic{figure}}%
  \setcounter{theorem}{0}\renewcommand{\thetheorem}{S\arabic{theorem}}%
  \setcounter{proposition}{0}\renewcommand{\theproposition}{S\arabic{proposition}}%
  \setcounter{corollary}{0}\renewcommand{\thecorollary}{S\arabic{corollary}}%
  \setcounter{lemma}{0}\renewcommand{\thelemma}{S\arabic{lemma}}%
  \setcounter{definition}{0}\renewcommand{\thedefinition}{S\arabic{definition}}%
  \setcounter{condition}{0}\renewcommand{\thecondition}{S\arabic{condition}}%
  \setcounter{example}{0}\renewcommand{\theexample}{S\arabic{example}}%
  \begin{center}\LARGE Supplementary material\end{center}\bigskip}

\title{Necessary and sufficient graphical conditions\\ for the napkin formula}
\author{Santtu Tikka\\[2pt]
  \normalsize Department of Mathematics and Statistics\\
  \normalsize University of Jyvaskyla, Finland\\
  \normalsize\texttt{santtu.tikka@jyu.fi}}
\date{}

\begin{document}

\maketitle

\input{napkin_paper_text}

\bibliographystyle{plainnat}
\bibliography{references_preprint}

\startsupplement

\input{supplement_text}

\end{document}

%% file: napkin_paper_text.tex

\begin{abstract}
The napkin formula is a ratio that expresses the effect of a treatment on an outcome through two further sets of observed variables. It can be correct when unobserved common causes rule out adjustment for covariates. Recent estimators, including semiparametric ones, presuppose that it identifies the effect. This was known only under sufficient graphical conditions, although the formula can also be correct in graphs that violate them. We show that the formula is a conditional distribution in an auxiliary model, and that it identifies the effect if and only if the graph of this model has two simple properties. Equivalently, the causal graph satisfies four conditions that can be checked by simple searches. The result holds for sets of any size and extends to covariates. When every set is a single variable and the treatment affects the outcome directly, the napkin graph is the only graph in which the formula is valid but adjustment for a subset of the other two variables is not. In larger graphs, it can be valid although neither adjustment nor the known sufficient criterion applies. In contrast to the front-door formula, it can be correct in every linear Gaussian model of a graph and still fail badly in other models of the same graph.
\end{abstract}


\section{Introduction}

\begin{figure}[t]
\centering\captionwidth
\begin{tikzpicture}[causal, x=1.2cm, y=0.9cm]
\begin{scope}[xshift=0cm]
\node at (-0.1,1.0) {(a)};
\node (W) at (0,0) {$W$}; \node (Z) at (1,0) {$Z$}; \node (X) at (2,0) {$X$}; \node (Y) at (3,0) {$Y$};
\draw[dir] (W)--(Z); \draw[dir] (Z)--(X); \draw[dir] (X)--(Y);
\draw[bid] (W) to[out=40,in=140] (X); \draw[bid] (W) to[out=62,in=125] (Y);
\end{scope}
\begin{scope}[xshift=5.0cm]
\node at (-0.1,1.0) {(b)};
\node (W) at (0,0) {$W_1$}; \node (Z) at (1,0) {$Z$}; \node (X) at (2,0) {$X$}; \node (Y) at (3,0) {$Y$};
\draw[dir] (W)--(Z); \draw[dir] (Z)--(X); \draw[dir] (X)--(Y);
\draw[bid] (W) to[out=40,in=140] (X); \draw[bid] (W) to[out=62,in=125] (Y);
\node (V) at (1,-0.8) {$W_2$}; \draw[dir] (Z)--(V);
\end{scope}
\begin{scope}[xshift=10.0cm]
\node at (-0.1,1.0) {(c)};
\node (W) at (0,0) {$W_1$}; \node (Z) at (1,0) {$Z$}; \node (X) at (2,0) {$X$}; \node (Y) at (3,0) {$Y$};
\draw[dir] (W)--(Z); \draw[dir] (Z)--(X); \draw[dir] (X)--(Y);
\draw[bid] (W) to[out=40,in=140] (X); \draw[bid] (W) to[out=62,in=125] (Y);
\node (V) at (2,-0.8) {$W_2$}; \draw[dir] (X)--(V);
\end{scope}
\end{tikzpicture}
\caption{The napkin graph (a) and two graphs with $W=\{W_1,W_2\}$. Solid arrows are directed edges, and dashed arrows are bidirected edges. The formula is valid in (a) and (b) but not in (c).}
\label{fig:napkin}
\end{figure}
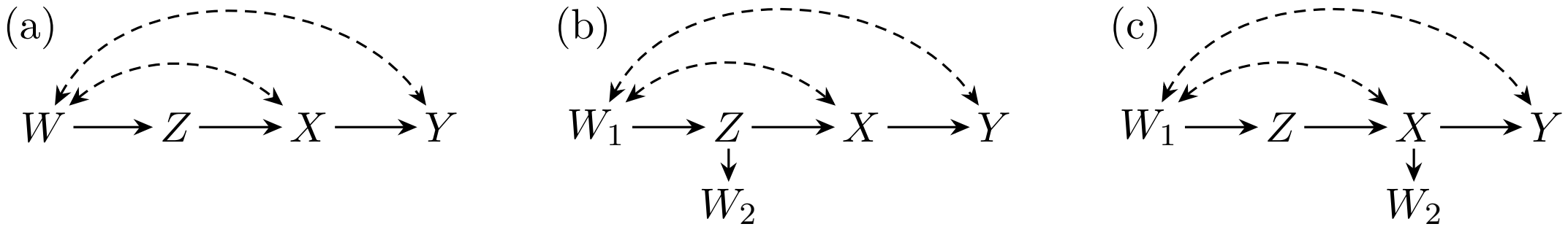

Unobserved common causes can make it impossible to estimate a causal effect by adjustment for covariates. \citet{helske2021} meet this problem in a study of the effect of education $X$ on income $Y$. They also observe the socioeconomic status $W$ of the parents and the grade point average $Z$ in primary school. Apart from additional covariates, their causal graph is that of Fig.~\ref{fig:napkin}(a), which \citet[Ch.~7]{pearl2018} call the napkin graph. In this graph, $W$ shares one unobserved cause with $X$ and another one with $Y$. Without adjustment, $X$ and $Y$ are confounded through $W$, whereas adjustment for $W$ or $Z$ creates a new dependence between them. Yet the effect can be computed from the distribution of the observed variables, because the distribution of $Y$ under an intervention on $X$ equals the napkin formula
\begin{equation}\label{eq:formula}
\phi(y\mid x;z)=\frac{\sum_{w}p(x,y\mid z,w)\,p(w)}{\sum_{w}p(x\mid z,w)\,p(w)} .
\end{equation}
We then say that the formula identifies the effect. As $p(x,y\mid z,w)\,p(w)=p(w,z,x,y)/p(z\mid w)$, the formula is the conditional distribution of $Y$ given $X$ among the units with $Z=z$, where each unit is weighted by $1/p(z\mid w)$ \citep{jung2020}.

The value $z$ appears on the right of \eqref{eq:formula}, but the distribution of $Y$ under an intervention on $X$ does not depend on it. \citet{helske2021} therefore call $Z$ a trapdoor variable. That the formula does not depend on $z$ is a constraint on the observed distribution that is not a conditional independence \citep{tian2002testable}.

Recent work has made much progress on estimation. \citet{helske2021} study parametric and Bayesian estimators, \citet{jung2020} propose weighting estimators, and the general approaches of \citet{bhattacharya2022} and \citet{jung2021} cover every effect that can be identified from a causal graph. Most recently, \citet{guo2026} developed robust semiparametric estimators for the napkin graph and the theory of efficient estimation under the constraint. In this graph, all of these methods estimate the value of \eqref{eq:formula} and presuppose that it is the causal effect. That the formula identifies the effect is thus a prerequisite for estimation of any kind. If it does not, even an efficient and robust estimator converges to a quantity without a causal interpretation. In Section~\ref{sec:proof}, the formula gives an outcome the probability $0.80$ under one treatment and $0.45$ under another, although the treatment has no effect. As applications rarely match the napkin graph exactly, an investigator must know whether the formula is correct in the assumed graph and which variables may be included in $W$ and $Z$.

Complete identification algorithms \citep{shpitser2006,huang2006} determine whether some formula for the effect exists, but not whether a given formula is correct, and these are different problems \citep{freni2026verify}. The second problem arises when an estimator is available for a particular formula, or when one formula is to be defended under several candidate graphs. \citet{tikka2026} checks whether a derivation of a formula in one graph remains correct in another, which is sufficient but not necessary. Conditions for a specific formula that are both necessary and sufficient are known for adjustment \citep{shpitser2010,perkovic2018}. They underlie algorithms that find valid adjustment sets \citep{vanderzander2019} and results on which set gives the smallest asymptotic variance \citep{henckel2022,smucler2022}. For the front-door formula, such conditions were found only recently \citep{freni2026front}. For the napkin formula, only sufficient conditions are available. The most general one that we are aware of is the surrogate criterion of \citet{jung2020}, which is not necessary.

We give necessary and sufficient conditions for the napkin formula. For a fixed value $z$, the formula is the conditional distribution of $Y$ given $X$ in an auxiliary model, in which $Z$ is fixed at $z$ but $W$ keeps its distribution. The formula identifies the effect if and only if the graph of this model has two simple properties (Theorem~\ref{thm:aux}) or, equivalently, the causal graph satisfies four conditions (Theorem~\ref{thm:main}). The sets $W$, $Z$, $X$ and $Y$ may have any size, and the result extends to covariates (Corollary~\ref{cor:covariates}). The napkin formula differs from the front-door formula in two ways that require this approach. First, the minimal sets for which the front-door formula is valid are exactly the minimal sets that satisfy a simpler sufficient criterion \citep{vanderzander2026}, whereas we give a graph in which every variable is needed for the napkin formula but the surrogate criterion fails. Second, linear Gaussian models are not sufficient to decide whether the napkin formula is valid (Proposition~\ref{prop:gauss}). For single variables and a direct effect of $X$ on $Y$, the napkin graph is the only graph in which the formula is valid and cannot be replaced by adjustment (Corollary~\ref{cor:single}).

\section{Causal graphs and the napkin formula}\label{sec:setting}

Let $\mathcal{G}$ be an acyclic directed mixed graph \citep{richardson2003} whose nodes are the observed variables. Such a graph has directed edges $A\to B$, which form no directed cycle, and bidirected edges $A\leftrightarrow B$, which here represent unobserved common causes. Two nodes may be joined by one edge of each kind. An edge between $A$ and $B$ is into $B$ if it is $A\to B$ or $A\leftrightarrow B$, and it is out of $B$ if it is $B\to A$. If a directed path leads from $A$ to $B$, then $B$ is a descendant of $A$.

A walk is a sequence of nodes together with an edge between each two consecutive nodes. Unlike a path, a walk may visit a node more than once. All nodes of a walk except the first and the last are its inner nodes. At each visit, an inner node is a collider if both adjacent edges are into it. Two sets $A$ and $B$ are m-separated given a set $S$ \citep{richardson2003}, written $A\indep B\mid S$, if there is no path between them on which every collider is in $S$ or has a descendant in $S$ and no other inner node is in $S$. Variables that are m-separated given $S$ are conditionally independent given $S$ in every causal model of $\mathcal{G}$.

Let $\mathcal{H}$ be any acyclic directed mixed graph. Deleting all edges into $A$ gives $\mathcal{H}_{\overline{A}}$, deleting all edges out of $B$ gives $\mathcal{H}_{\underline{B}}$, and deleting both gives $\mathcal{H}_{\overline{A}\underline{B}}$. The latent projection \citep[Definition~A.2]{verma1990,richardson2023} is an operation on $\mathcal{H}$ and a subset $R$ of its nodes. It gives the graph $\mathcal{H}(R)$ that has nodes $R$ and contains $A\to B$ if $\mathcal{H}$ has a directed path from $A$ to $B$, and $A\leftrightarrow B$ if $\mathcal{H}$ has a path without colliders between $A$ and $B$ that is into $A$ and into $B$ at its ends, with all inner nodes outside $R$. Both graphs have the same m-separations in~$R$.

A causal model of $\mathcal{G}$ consists of an acyclic graph with directed edges only, whose nodes are the observed variables and finitely many unobserved ones, and of the conditional density of each node given its parents. The latent projection of this graph onto the observed variables must be $\mathcal{G}$, and their joint density $p$ must be positive. Variables can be discrete or continuous, and sums over continuous variables are integrals.

Let $W$, $Z$, $X$ and $Y$ be disjoint sets of observed variables, with $X$ and $Y$ nonempty. We write $p\{y\mid\doo(x)\}$ for the density of $Y$ after an intervention that sets $X$ to $x$ \citep{pearl1995}.

\begin{definition}\label{def:valid}
The napkin formula is valid in $\mathcal{G}$, or identifies the effect of $X$ on $Y$ in $\mathcal{G}$, if $\phi(y\mid x;z)=p\{y\mid\doo(x)\}$ holds in every causal model of $\mathcal{G}$ for almost all $x$, $y$ and $z$.
\end{definition}

So a valid formula does not depend on $z$. Validity depends on $\mathcal{G}$ only through $\mathcal{G}(W\cup Z\cup X\cup Y)$, as Theorem~\ref{thm:aux} will show. Henceforth, $\mathcal{P}$ always denotes this latent projection.

\section{A sufficient criterion that is not necessary}\label{sec:known}

The following conditions justify the usual derivation of the formula by the do-calculus \citep{pearl1995}.

\begin{definition}[Surrogate criterion; cf.\ Jung et al., 2020, Definition~4]\label{def:surrogate}
The pair $(W,Z)$ satisfies the surrogate criterion if
{\rm (a)} no node of $W$ is a descendant of a node of $Z$, and $Z\indep X\cup Y\mid W$ in $\mathcal{G}_{\underline{Z}}$;
{\rm (b)} $X\indep Y\mid Z$ in $\mathcal{G}_{\overline{Z}\underline{X}}$; and
{\rm (c)} $Y\indep Z\mid X$ in $\mathcal{G}_{\overline{Z\cup X}}$.
\end{definition}

By (a), adjustment for $W$ gives the joint effect of $Z$ on $X$ and $Y$, so the numerator and the denominator of \eqref{eq:formula} are $p\{x,y\mid\doo(z)\}$ and $p\{x\mid\doo(z)\}$. Their ratio is $p\{y\mid\doo(z),x\}$, which equals $p\{y\mid\doo(z),\doo(x)\}$ by (b) and $p\{y\mid\doo(x)\}$ by (c). So the napkin formula is valid if $(W,Z)$ satisfies the surrogate criterion \citep[Theorem~3]{jung2020}, as in the napkin graph. \citet{jung2020} allow a more general form of~(a), which in general leads to another formula. The next example shows that the criterion is not necessary.

\begin{example}\label{ex:surrogate}
In the graph of Fig.~\ref{fig:napkin}(b), an additional variable $W_2$ depends only on $Z$. If $Z$ is a grade point average, $W_2$ may be a later record of the same grades. For $W=\{W_1,W_2\}$, the surrogate criterion fails, because $W_2$ is a descendant of $Z$. However, $W_2\indep\{W_1,X,Y\}\mid Z$, so $p(x,y\mid z,w_1,w_2)=p(x,y\mid z,w_1)$. Summing over $w_2$ in \eqref{eq:formula} gives the napkin formula with $W_1$ in place of $W$, which is valid by the surrogate criterion.
\end{example}

The graph of Fig.~\ref{fig:napkin}(c) differs from this one only in that $W_2$ depends on $X$ instead of $Z$. We will see that the formula is then not valid, so a complete criterion must separate the two cases. For the front-door formula, \citet{freni2026front} obtain one by first removing all variables that do not change the formula and then checking a simpler criterion. The next example shows that this is not enough here.

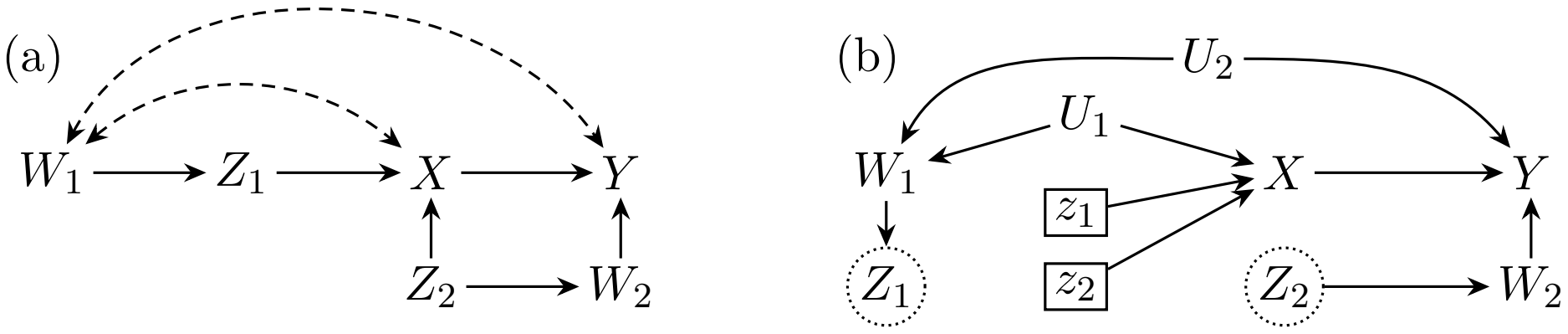
\begin{figure}[t]
\centering\captionwidth
\begin{tikzpicture}[causal, x=1.5cm, y=0.9cm, old/.style={draw, semithick, densely dotted, circle, inner sep=0.8pt}, fixed/.style={draw, semithick, rectangle, inner sep=2pt}]
\begin{scope}
\node at (-0.1,1.0) {(a)};
\node (W1) at (0,0) {$W_1$}; \node (Z1) at (1,0) {$Z_1$}; \node (X) at (2,0) {$X$}; \node (Y) at (3,0) {$Y$};
\node (Z2) at (2,-1) {$Z_2$}; \node (W2) at (3,-1) {$W_2$};
\draw[dir] (W1)--(Z1); \draw[dir] (Z1)--(X); \draw[dir] (X)--(Y);
\draw[bid] (W1) to[out=40,in=140] (X); \draw[bid] (W1) to[out=62,in=125] (Y);
\draw[dir] (Z2)--(X); \draw[dir] (Z2)--(W2); \draw[dir] (W2)--(Y);
\end{scope}
\begin{scope}[xshift=6.6cm]
\node at (-0.1,1.0) {(b)};
\node (W1) at (0,0) {$W_1$}; \node[old] (Z1) at (0,-1) {$Z_1$}; \node[fixed] (z1) at (1,-0.35) {$z_1$}; \node[fixed] (z2) at (1,-1) {$z_2$};
\node (X) at (2.1,0) {$X$}; \node (Y) at (3.4,0) {$Y$}; \node[old] (Z2) at (2.1,-1) {$Z_2$}; \node (W2) at (3.4,-1) {$W_2$};
\node (U1) at (1.05,0.5) {$U_1$}; \node (U2) at (1.7,1) {$U_2$};
\draw[dir] (W1)--(Z1); \draw[dir] (z1)--(X); \draw[dir] (z2)--(X); \draw[dir] (X)--(Y); \draw[dir] (Z2)--(W2); \draw[dir] (W2)--(Y);
\draw[dir] (U1)--(W1); \draw[dir] (U1)--(X); \draw[dir] (U2) to[out=180,in=62] (W1); \draw[dir] (U2) to[out=0,in=130] (Y);
\end{scope}
\end{tikzpicture}
\caption{The graph of Example~\ref{ex:both} (a) and the graph $\mathcal{A}$ of its auxiliary model (b). Circles mark discarded values, squares mark fixed values, and $U_1$ and $U_2$ are noise terms. Noise terms that enter only one equation are omitted.}
\label{fig:both}
\end{figure}

\begin{example}\label{ex:both}
The graph of Fig.~\ref{fig:both}(a) extends the napkin graph by the path $X\leftarrow Z_2\to W_2\to Y$. No subset of $\{W_1,W_2,Z_1,Z_2\}$ is valid for adjustment. The node $W_1$ and its descendant $Z_1$ must be left out, because $W_1$ is a collider on $X\leftrightarrow W_1\leftrightarrow Y$, and then $X$ and $Y$ remain dependent through $X\leftarrow Z_1\leftarrow W_1\leftrightarrow Y$. The surrogate criterion fails for every choice of $W$ and $Z$ among these variables, because (b) requires that $Z$ contains $Z_2$ or $W_2$, whereas (c) requires that it contains neither. The napkin formula is nevertheless valid for $W=\{W_1,W_2\}$ and $Z=\{Z_1,Z_2\}$, because
\[
\sum_wp(x,y\mid z,w)\,p(w)=p\{x\mid\doo(z)\}\sum_{w_2}p\{y\mid\doo(x),\doo(w_2)\}\,p(w_2).
\]
Summing over $w_1$ removes the dependence between the unobserved causes of $X$ and $Y$, as in the napkin graph, and summing over $w_2$ adjusts for the additional path. The first factor cancels from the ratio, and the remaining sum is $p\{y\mid\doo(x)\}$. No other choice of $W$ and $Z$ among these variables gives a valid formula.
\end{example}

\section{The auxiliary model}\label{sec:aux}

Fix a value $z$. The function $p(w)\,p(x,y\mid z,w)$ is then a joint density of $(W,X,Y)$, and $\phi(y\mid x;z)$ is the conditional density of $Y$ given $X=x$ under it. We construct an auxiliary model, which is a random procedure that generates $W$, $X$ and $Y$ with this joint density, and compare its causal structure with that of the original model. Each variable in a causal model of $\mathcal{P}$ is a function of its parents and of independent noise terms, and only nodes joined by a bidirected edge share noise terms.

Let $V$ consist of $W\cup Z$ and all nodes from which a directed path leads to $W\cup Z$ in $\mathcal{P}$. By the factorization of \citet{tian2002}, $V$ divides into sets, called districts, such that two nodes are in the same district if a path of bidirected edges in $V$ joins them. The density of $V$ is a product with one factor for each district, which depends only on the nodes of the district and their parents. We attach to each district the parents of its nodes, and combine districts that then share a node of $X\cup Y$ into groups. Then the values of $X$ and $Y$ in different groups are independent given $(z,w)$.

The auxiliary model has four stages. First, all noise terms are drawn, and the nodes in $V$ are computed from their equations. The values of $W$ are kept, whereas those of $Z$ are discarded and replaced by $z$. Secondly, in each group that contains a node of $Z$, the values of $X$ and $Y$ are discarded as well. They are drawn again, with a new noise term, from their joint conditional distribution given $(z,w)$. Thirdly, for each district in these groups, the noise terms that it shares with nodes outside $V$ are drawn again, given the current values of its nodes and their parents. Finally, the nodes outside $V$ are computed from their equations.

Let $\mathcal{A}$ be the graph that has a node for each value and each noise term in this procedure, including the discarded values and the fixed values in $z$, and edges into each node from the nodes used to generate it. In $\mathcal{A}$, we write $X$ and $Y$ for their final values.

\begin{theorem}\label{thm:aux}
The napkin formula is valid in $\mathcal{G}$ if and only if $\mathcal{A}_{\underline{X}}$ has the following properties.
{\rm (a)} No path without colliders joins $X$ and $Y$.
{\rm (b)} No directed path leads to $Y$ from a fixed value in $z$, from a discarded value of $X$, or from a noise term that is drawn in the second or third stage.
\end{theorem}

By (a), conditioning on $X=x$ is the same as setting $X$ to $x$ in the auxiliary model. By (b), once $X$ is set to $x$, everything that affects $Y$ is generated as in the original model. So if both hold, $\phi(y\mid x;z)=p\{y\mid\doo(x)\}$. The converse is discussed in Section~\ref{sec:proof}.

In the graph of Fig.~\ref{fig:both}(a), no directed path leads from $X$ or $Y$ to $W\cup Z$, so only the values of $Z$ are discarded. Figure~\ref{fig:both}(b) shows why the formula is valid. The unobserved causes $U_1$ and $U_2$ meet only in the collider $W_1$, and $W_2$ depends on the discarded value of $Z_2$, whereas $X$ depends on the fixed value $z_2$. In Fig.~\ref{fig:napkin}(c), by contrast, $X$ affects $W_2$, so its value is drawn again given $z$ and $w$. The noise term $U$ that $W_1$ shares with $Y$ is drawn again as well, because $W_1$ and $X$ are in the same district. Both new values depend on $w_1$, so $\mathcal{A}_{\underline{X}}$ contains the path $X\leftarrow W_1\to U\to Y$, and the formula is not valid. The practical lesson is that a variable affected by the treatment can invalidate the formula if it is included in $W$, even if it affects no other variable.

\section{Conditions on the causal graph}\label{sec:main}

The following conditions show directly which feature of the graph makes the formula fail. They depend on whether the nodes in $W$ carry a dependence with $Y$, and whether they carry one with $Z$. All walks in this section are walks in $\mathcal{P}$.

\begin{definition}\label{def:tied}
A node $W_0\in W$ is tied to $Y$ if there is a walk without colliders from $W_0$ to a node of $Y$ such that {\rm (a)} no node of $X$ comes after the last node of $W$ on the walk, and {\rm (b)} if a node of $X$ lies between two consecutive nodes of $W$ on the walk, then a node of $Z$ also lies between these two. Such a walk is called a tie of $W_0$.
\end{definition}

\begin{definition}\label{def:linked}
A node $W_0\in W$ is linked to $Z$ if $W_0\indep Z\mid W\setminus\{W_0\}$ does not hold in $\mathcal{P}_{\underline{W_0}}$.
\end{definition}

For example, $W_0$ is tied to $Y$ if an edge joins them, and linked to $Z$ if there is an edge from $Z$ into $W_0$. Property (b) in Definition~\ref{def:tied} is needed because $x$ is fixed in \eqref{eq:formula}. For fixed $x$, two nodes of $W$ that are dependent only through a node of $X$ are independent under $p(w)\,p(x,y\mid z,w)$, but not if a node of $Z$ lies between them. We call a walk a collider walk if every inner node lies in $W\cup Z$ and is a collider. A single edge is a collider walk.

\begin{condition}\label{c1}
$Y\indep Z\mid W$ in $\mathcal{P}_{\underline{X}}$.
\end{condition}

\begin{condition}\label{c2}
No directed path from $X$ to $Y$ has a node of $Z$ directly after its last node of $X$.
\end{condition}

\begin{condition}\label{c3}
No edge between $X$ and $Y$ is into $X$. If $W_0\in W$ is tied to $Y$, there is no edge $W_0\to X_0$ with $X_0\in X$. If $W_0$ has a tie that starts with an edge out of $W_0$, there is no edge $W_0\leftrightarrow X_0$ with $X_0\in X$ either.
\end{condition}

\begin{condition}\label{c4}
If a collider walk leads from a node of $X\cup Y$ to a node $W_0\in W$ that is tied to $Y$, then no inner node of this walk lies in $Z$ or is linked to $Z$. If, in addition, the last edge of the walk is into $W_0$, then $W_0$ is not linked to $Z$.
\end{condition}

\begin{theorem}\label{thm:main}
The napkin formula is valid in $\mathcal{G}$ if and only if $\mathcal{P}$ satisfies Conditions~\ref{c1}--\ref{c4}.
\end{theorem}

\begin{figure}[t]
\centering\captionwidth
\begin{tikzpicture}[causal, y=0.85cm, x=1.35cm]
\begin{scope}
\node at (-0.3,1.35) {(a)};
\node (Z) at (0,1) {$Z$}; \node (W) at (0.8,1) {$W$}; \node (X) at (0,0) {$X$}; \node (Y) at (0.8,0) {$Y$};
\draw[dir] (Z)--(Y);
\end{scope}
\begin{scope}[xshift=2.2cm]
\node at (-0.3,1.35) {(b)};
\node (Z) at (0,1) {$Z$}; \node (W) at (0.8,1) {$W$}; \node (X) at (0,0) {$X$}; \node (Y) at (0.8,0) {$Y$};
\draw[dir] (X)--(Z); \draw[dir] (Z)--(W); \draw[dir] (W)--(Y);
\end{scope}
\begin{scope}[xshift=4.4cm]
\node at (-0.3,1.35) {(c)};
\node (Z) at (0,1) {$Z$}; \node (W) at (0.8,1) {$W$}; \node (X) at (0,0) {$X$}; \node (Y) at (0.8,0) {$Y$};
\draw[dir] (W)--(X); \draw[dir] (W)--(Y);
\end{scope}
\begin{scope}[xshift=6.6cm]
\node at (-0.3,1.35) {(d)};
\node (Z) at (0,1) {$Z$}; \node (W) at (0.8,1) {$W$}; \node (X) at (0,0) {$X$}; \node (Y) at (0.8,0) {$Y$};
\draw[dir] (X)--(Z); \draw[dir] (W)--(Z); \draw[dir] (W)--(Y);
\end{scope}
\begin{scope}[xshift=8.8cm]
\node at (-0.3,1.35) {(e)};
\node (Z) at (0,1) {$Z$}; \node (W) at (0.8,1) {$W$}; \node (X) at (0,0) {$X$}; \node (Y) at (0.8,0) {$Y$};
\draw[dir] (Z)--(W); \draw[dir] (X)--(W); \draw[dir] (W)--(Y);
\end{scope}
\begin{scope}[xshift=11.0cm]
\node at (-0.3,1.35) {(f)};
\node (Z) at (0,1) {$Z$}; \node (W2) at (0.9,1) {$W_2$}; \node (W1) at (1.9,1) {$W_1$}; \node (X) at (0.9,0) {$X$}; \node (Y) at (1.9,0) {$Y$};
\draw[dir] (W1)--(Y); \draw[dir] (X)--(W2); \draw[bid] (W1)--(W2); \draw[bid] (X)--(Z);
\end{scope}
\end{tikzpicture}
\caption{Graphs in which the napkin formula is not valid. In (f), $W=\{W_1,W_2\}$. The only violated condition is Condition~\ref{c1} in (a), \ref{c2} in (b), \ref{c3} in (c), and \ref{c4} in (d), (e) and (f).}
\label{fig:small}
\end{figure}
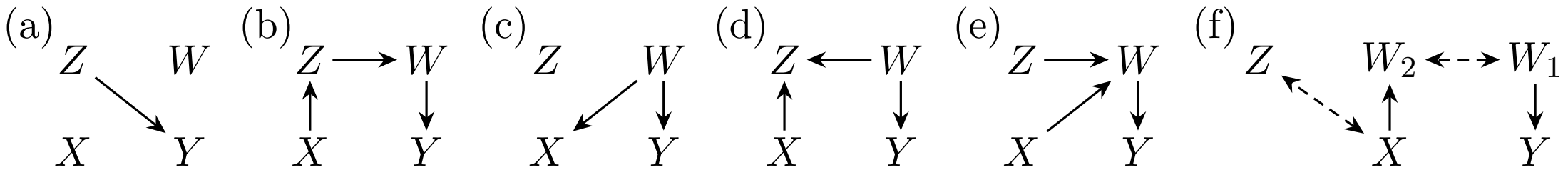

Figure~\ref{fig:small} shows graphs that violate one condition each. In Fig.~\ref{fig:small}(a), $Z$ affects $Y$ directly, and the formula depends on $z$. In Fig.~\ref{fig:small}(b), conditioning on $z$ blocks an effect of $X$ on $Y$ that passes through $Z$. In Fig.~\ref{fig:small}(c), the formula reduces to $p(y\mid x)$ and reports a dependence due to the common cause $W$. Condition~\ref{c4} concerns colliders. In Fig.~\ref{fig:small}(d), the collider $Z$ is fixed at $z$, which makes $X$ and $W$ dependent. If a collider in $W$ is not linked to $Z$, then $z$ tells nothing about its causes once $w$ is known, and summing over it leaves no dependence between them. If it is linked to $Z$, as in Fig.~\ref{fig:small}(e) and (f), a dependence remains.

In Fig.~\ref{fig:napkin}(c), $X$ is a collider on the path $Z\to X\leftrightarrow W_1$ and has the descendant $W_2$. So $W_1$ is linked to $Z$, and as it is also tied to $Y$, the edge $X\leftrightarrow W_1$ violates Condition~\ref{c4}. In the napkin graph and in Fig.~\ref{fig:napkin}(b), the corresponding node is not linked to $Z$.

The conditions can be checked by searches that extend walks edge by edge, in a number of steps that is at most proportional to the number of nodes and edges of $\mathcal{G}$. The Supplementary Material describes the searches, which do not require that the latent projection is computed and return a walk that violates a condition if there is one.

\begin{corollary}\label{cor:single}
Let $W$, $Z$, $X$ and $Y$ be single variables, and suppose that $\mathcal{P}$ contains the edge $X\to Y$ and that the napkin formula is valid in $\mathcal{G}$. If $\mathcal{P}$ is not the napkin graph, then $p\{y\mid\doo(x)\}$ equals $p(y\mid x)$ in every causal model of $\mathcal{G}$ or $\sum_wp(y\mid x,w)\,p(w)$ in every causal model of $\mathcal{G}$. If $\mathcal{P}$ is the napkin graph, adjustment is not valid for any subset of $\{W,Z\}$.
\end{corollary}

Without the edge $X\to Y$, there are three further exceptions, in which $X$ has no effect on $Y$. They have the edges $W\to Z\to X$, $W\leftrightarrow X$ and at least one of $W\leftrightarrow Y$ and $Y\to W$. The next result covers the formula that conditions on covariates and averages over them.

\begin{corollary}\label{cor:covariates}
Let $C$ be a set of further observed variables that contains no descendant of a node in $W\cup Z\cup X\cup Y$. Let $\mathcal{Q}$ be the graph obtained from $\mathcal{G}(W\cup Z\cup X\cup Y\cup C)$ by joining two nodes outside $C$ by a bidirected edge if a path of bidirected edges with all inner nodes in $C$ connects them, and then deleting $C$. The equation
\begin{equation}\label{eq:covariates}
p\{y\mid\doo(x)\}=\sum_cp(c)\,\frac{\sum_wp(x,y\mid z,w,c)\,p(w\mid c)}{\sum_wp(x\mid z,w,c)\,p(w\mid c)}
\end{equation}
holds in every causal model of $\mathcal{G}$ for almost all $x$, $y$ and $z$ if and only if $\mathcal{Q}$ satisfies Conditions~\ref{c1}--\ref{c4}.
\end{corollary}

In the graph that \citet{helske2021} and \citet{guo2026} use for the effect of education on income, $C$ consists of sex and an aptitude score. Both have directed edges to $Z$, $X$ and $Y$, and the score shares an unobserved cause with $W$. Then $\mathcal{Q}$ is the napkin graph, so \eqref{eq:covariates} is correct. Including the covariates in $W$ or in $Z$ instead would violate Condition~\ref{c3} or Condition~\ref{c1}, respectively.

\section{Why the conditions are necessary}\label{sec:proof}

If a condition fails, then $\mathcal{P}$ contains one of finitely many types of walks. For each type we construct a causal model of $\mathcal{G}$ in which the formula fails. Since the nodes of the model may be vectors, each visit of a walk to a node can be treated as a separate node. All violations of Condition~\ref{c4} rest on the same mechanism. A collider in $W$ that is linked to $Z$ has different distributions in $p(w)$ and in $p(w\mid z)$, so summing over it leaves a dependence between its causes, and a tie transmits this dependence to $Y$.

The models in this construction are not linear, and this cannot be avoided, in contrast to the front-door formula \citep[Corollary~4.12]{freni2026front}. A linear Gaussian model is a causal model in which each variable is a linear function of its parents plus independent normal noise.

\begin{proposition}\label{prop:gauss}
In the graph of Fig.~\ref{fig:small}(f), $\phi(y\mid x;z)=p\{y\mid\doo(x)\}$ holds in every linear Gaussian model, but the napkin formula is not valid.
\end{proposition}

In this graph, $W_1$ is independent of $X$ and $Z$. In a Gaussian model, $W_1$ therefore remains independent of $X$ under the density $p(w)\,p(x\mid z,w)$, because this requires only that a covariance is zero. In general, the strength of the dependence between $X$ and $W_2$ can differ between the values of $W_1$, and then $X$ and $W_1$ become dependent. The error can be large. For example, let all variables take the values $0$ and $1$, and let $X$ and $W_1$ be independent and uniformly distributed. Let each of the events $Z=X$ and $Y=W_1$ have probability $19/20$, independently of the other variables. If $W_1=1$, let $W_2=X$ with probability $19/20$, and if $W_1=0$, let $W_2$ be uniformly distributed. As $X$ has no effect on $Y$, $p\{y\mid\doo(x)\}=1/2$. For $y=z=1$, however, the value of \eqref{eq:formula} is $0.80$ if $x=0$ and $0.45$ if $x=1$. The first value tends to $1$ if $19/20$ is replaced by probabilities that tend to~$1$. So tests that evaluate a formula in randomly drawn models \citep{freni2026verify} should not rely on linear Gaussian models here. Models with finitely many values suffice by the proof of Theorem~\ref{thm:main}.

\section{Discussion}

Theorem~\ref{thm:main} decides whether the formula is valid for given sets $W$ and $Z$. An investigator who can still choose these sets may first look for a valid adjustment set, then for sets that satisfy the surrogate criterion, and use Theorem~\ref{thm:main} if there are none. For adjustment and for the front-door formula, valid sets can be constructed in a number of steps proportional to the size of the graph \citep{vanderzander2019,vanderzander2026}. For the napkin formula, this question is open. The number of pairs $(W,Z)$ triples with each additional variable, and a construction that is more efficient than a search through all pairs must take into account that valid choices of $W$ cannot always be combined. If a node $W_3$ with the edges $W_1\leftrightarrow W_3\leftrightarrow W_2$ is added to Fig.~\ref{fig:napkin}(b), then $\{W_1,W_2\}$ and $\{W_1,W_3\}$ are valid choices of $W$, but no valid choice contains all three nodes.

When several pairs $(W,Z)$ satisfy the conditions, it is natural to ask which one leads to the smallest asymptotic variance, as has been done for adjustment. \citet{guo2026} gain efficiency in the napkin graph from the constraint that the formula does not depend on $z$, and Theorem~\ref{thm:main} describes all graphs in which this can be sought. They also average the numerator and the denominator of \eqref{eq:formula} over an arbitrary density of $z$. If this ratio is correct for all densities, then \eqref{eq:formula} is valid, so our results cover this case but not the ratio for one particular density.

\section*{Statement on AI use}

During the preparation of this work the author used Claude Opus 5.6 (Anthropic) in order to explore candidate conditions, derive and draft the proofs, construct the examples, and draft and revise the text. After using this tool/service the author reviewed and edited the content as necessary and takes full responsibility for the content of the publication.

%

\section*{Supplementary material}

The Supplementary Material contains all proofs and describes how to check the conditions.

%% file: supplement_text.tex

\section{Preliminaries}\label{sec:prelim}

\subsection{Notation}

We use the definitions of the paper and refer to its numbered statements without the prefix S. For a value $z$ of $Z$ we write
\[
q_z(x,y)=\sum_wp(x,y\mid z,w)\,p(w),\qquad \phi(y\mid x;z)=\frac{q_z(x,y)}{\sum_{y'}q_z(x,y')} .
\]
The set $R=W\cup Z\cup X\cup Y$ contains the nodes that occur in the formula, and $\mathcal{P}=\mathcal{G}(R)$ is the latent projection of $\mathcal{G}$ onto $R$. We use two properties of the latent projection. It can be carried out in steps, so if the latent projection of a graph $\mathcal{D}$ onto the observed variables is $\mathcal{G}$, then $\mathcal{D}(R)=\mathcal{G}(R)=\mathcal{P}$. It also preserves m-separations and the relation of being a descendant among the nodes in $R$. The same holds for $\mathcal{G}_{\overline{A}}$ and $\mathcal{P}_{\overline{A}}$, and for $\mathcal{G}_{\underline{A}}$ and $\mathcal{P}_{\underline{A}}$, if $A\subseteq R$ \citep[Lemma~A.2]{freni2026front}.

The proofs use walks rather than paths. Two sets $A$ and $B$ are m-separated given $S$ if and only if there is no walk between them on which all colliders but no other inner nodes are in $S$ \citep{vanderzander2019}.

We also use the three rules of the do-calculus \citep{pearl1995}. Let $A$, $B$, $T$ and $S$ be disjoint sets of observed variables. The first rule gives $p\{a\mid\doo(t),b,s\}=p\{a\mid\doo(t),s\}$ if $A\indep B\mid T\cup S$ in $\mathcal{G}_{\overline{T}}$. The second rule gives $p\{a\mid\doo(t),\doo(b),s\}=p\{a\mid\doo(t),b,s\}$ if $A\indep B\mid T\cup S$ in $\mathcal{G}_{\overline{T}\underline{B}}$. The third rule gives $p\{a\mid\doo(t),\doo(b)\}=p\{a\mid\doo(t)\}$ if $A\indep B\mid T$ in $\mathcal{G}_{\overline{T\cup B}}$.

\subsection{Reduction to the latent projection}

\begin{lemma}\label{lem:project}
If the napkin formula is valid in $\mathcal{P}$, then it is valid in $\mathcal{G}$.
\end{lemma}

\begin{proof}
Take a causal model of $\mathcal{G}$, and let $\mathcal{D}$ be its graph, which includes the unobserved variables. Then $\mathcal{D}(R)=\mathcal{P}$, because the latent projection can be carried out in steps. The density of the variables in $R$ is positive, because it is a marginal density of a positive density. So the same model is a causal model of $\mathcal{P}$ in which all nodes of $\mathcal{D}$ outside $R$ are unobserved. The formula and $p\{y\mid\doo(x)\}$ involve only variables in $R$, so they are unchanged. They agree because the formula is valid in $\mathcal{P}$.
\end{proof}

\subsection{Walks that link a node to $Z$}

\begin{lemma}\label{lem:link}
A node $W_0\in W$ is linked to $Z$ if and only if there is a walk in $\mathcal{P}$ from a node of $Z$ to $W_0$ whose last edge is into $W_0$ and on which each inner node is either a node of $W$ that is a collider or a node of $X\cup Y$ that is not a collider.
\end{lemma}

\begin{proof}
Suppose that there is such a walk. End it at its first visit to $W_0$. If this was an inner node, it was a collider, so the last edge is still into $W_0$. The walk now contains no edge out of $W_0$, so it is a walk in $\mathcal{P}_{\underline{W_0}}$. All its colliders but no other inner nodes are in $W\setminus\{W_0\}$. So $W_0$ and $Z$ are not m-separated given $W\setminus\{W_0\}$ in this graph.

Conversely, suppose that $W_0$ is linked to $Z$. Then there is a walk in $\mathcal{P}_{\underline{W_0}}$ from $Z$ to $W_0$ on which all colliders but no other inner nodes are in $W\setminus\{W_0\}$. End it at its first visit to $W_0$, and start it at its last visit to $Z$ before this. Its last edge is into $W_0$, because the graph contains no edge out of $W_0$. The inner nodes that are not colliders are neither in $W$ nor in $Z$, so they are in $X\cup Y$.
\end{proof}

We say that such a walk links $W_0$ to $Z$. In particular, each of Conditions 1--4 states that $\mathcal{P}$ contains no walk of a certain kind. So if $\mathcal{P}$ satisfies the conditions, they remain satisfied if edges are deleted.

\subsection{The surrogate criterion}

The derivation in Section~3 of the paper uses the do-calculus as follows. By (a) of Definition~2 and the second rule, $p(x,y\mid z,w)=p\{x,y\mid\doo(z),w\}$. As no node of $W$ is a descendant of a node of $Z$, the third rule gives $p(w)=p\{w\mid\doo(z)\}$. So $q_z(x,y)=p\{x,y\mid\doo(z)\}$, and the formula equals $p\{y\mid\doo(z),x\}$. By (b) and the second rule, this equals $p\{y\mid\doo(z),\doo(x)\}$. By (c) and the third rule, this equals $p\{y\mid\doo(x)\}$.

\section{The properties in Theorem 1 are sufficient}\label{sec:suff}

\subsection{Equations and districts}

In this section we define the auxiliary model in detail and show that the formula is valid if $\mathcal{A}_{\underline{X}}$ has the properties (a) and (b) in Theorem~1. Conditions 1--4 are not used here. By Lemma~\ref{lem:project}, it suffices to show that the formula is valid in $\mathcal{P}$. So take a causal model of $\mathcal{P}$. All variables outside $R$ are unobserved.

Every variable in a causal model can be written as a function of its parents and a noise term, where all noise terms are independent. Insert the equations of the unobserved variables into those of the observed ones. Then every node $A$ of $\mathcal{P}$ is a function of its parents in $\mathcal{P}$ and of a set of noise terms. The equations of two nodes share a noise term if and only if the two nodes are joined by a bidirected edge in $\mathcal{P}$. An intervention on $X$ replaces the equations of the nodes in $X$ by constants.

Let $V$ consist of $W\cup Z$ and all nodes from which a directed path leads to $W\cup Z$ in $\mathcal{P}$, and let $T$ be the set of all other nodes. So $T\subseteq X\cup Y$, and all parents of nodes in $V$ are in $V$. A district is a largest subset $E$ of $V$ such that any two nodes in $E$ are joined by a path of bidirected edges within $E$. The districts divide $V$ into disjoint sets, and nodes in different districts share no noise term. Let $\pa(E)$ be the set of parents of nodes in $E$ that are not in $E$ themselves. Then
\begin{equation}\label{eq:districts}
p(v)=\prod_E q_E\{e\mid \pa(E)\},
\end{equation}
where $q_E$ is the density of $E$ when the values of $\pa(E)$ are held fixed \citep{tian2002}. Moreover, given the values of all nodes in $V$, the noise terms of different districts are independent, and the distribution of the noise terms of $E$ depends only on the values of $E\cup\pa(E)$.

\subsection{Groups of districts}

Combine two districts $E$ and $E'$ if a node of $X\cup Y$ belongs to both $E\cup\pa(E)$ and $E'\cup\pa(E')$, and repeat this for as long as possible. This gives the groups of districts in Section~4 of the paper. The nodes of a group $M$ are the nodes of the sets $E\cup\pa(E)$ with $E\in M$. Each node of $X\cup Y$ in $V$ is a node of exactly one group. Nodes of $W$ and $Z$ can be nodes of several groups. Let $x_M$ and $y_M$ be the values of the nodes of $M$ in $X$ and in $Y$. Summing \eqref{eq:districts} over the nodes in $X\cup Y$ gives
\[
p(z,w)=\prod_M m_M,\qquad m_M=\sum_{x_M,y_M}\prod_{E\in M}q_E .
\]
Consequently, given $(z,w)$, the values $(x_M,y_M)$ of different groups are independent, with
\begin{equation}\label{eq:groupcond}
p(x_M,y_M\mid z,w)=\frac{1}{m_M}\prod_{E\in M}q_E ,
\end{equation}
which depends only on the values of the nodes of $M$.

\subsection{The auxiliary model}

Fix a value $z$ of $Z$. Let $z$ also denote the values of the individual nodes in $Z$. We call a node of $X\cup Y$ in $V$ kept if its group has no node in $Z$, and redrawn otherwise. The auxiliary model generates values of $W$, $X$ and $Y$ in four stages.

In the first stage, draw all noise terms and compute all nodes of $V$ by their equations. The nodes in $W$ and the kept nodes retain the values obtained here. The values obtained here for $Z$ and for the redrawn nodes are called discarded.

In the second stage, draw new values of the nodes in $X\cup Y$ for each group $M$ with a node in $Z$ from $p(x_M,y_M\mid z,w)$, where $z$ is the fixed value and $w$ comes from the first stage.

In the third stage, consider each district $E$ in such a group. Its nodes may share noise terms with nodes in $T$. Recall that $T$ consists of the nodes of $X\cup Y$ that are not in $V$, that is, the nodes from which no directed path leads to $W\cup Z$. So $T$ is not a district, and no district contains a node of $T$. Draw new values of the noise terms that the equations of $E$ share with those of the nodes in $T$, from their joint conditional distribution given the values of $E\cup\pa(E)$. Here $Z$ has the fixed value $z$, $W$ has its value from the first stage, and nodes in $X\cup Y$ have their values from the second stage.

In the fourth stage, compute the nodes in $T$ by their equations. A parent in $Z$ has the value $z$, other parents have their final values, and the noise terms come from the third stage if they were drawn there and from the first stage otherwise.

The final values of $X$ and $Y$ are the values from the first stage for kept nodes, from the second stage for redrawn nodes, and from the fourth stage for nodes in $T$.

\begin{lemma}\label{lem:law}
The final values of $W$, $X$ and $Y$ have the joint density $p(w)\,p(x,y\mid z,w)$.
\end{lemma}

\begin{proof}
Let $m_0$ be the sum, over the values of $Z$ and of all redrawn nodes, of the product of the $q_E$ for all districts in groups with a node in $Z$. By \eqref{eq:districts}, the density of $W$ and the kept nodes in the first stage is the product of $m_0$ and all $q_E$ in the other groups. By \eqref{eq:groupcond}, it equals $p(w)$ times the product of $p(x_M,y_M\mid z,w)$ over the groups $M$ without nodes in $Z$. The second stage supplies the factors of the remaining groups. So the final values of $W$ and of the nodes of $X\cup Y$ in $V$ have the density $p(w)\,p(\cdot\mid z,w)$. Given these values, the noise terms of the districts in groups without nodes in $Z$ have the conditional distribution that they have in the original model, because these terms do not occur in $m_0$. For the other districts, this holds by the third stage. So the noise terms that enter the equations of $T$ have the same conditional distribution as in the original model given $V$, at the values $z$ and $w$ and the final values of $X\cup Y$. Hence the fourth stage supplies the conditional density of $T$ given $V$.
\end{proof}

The graph $\mathcal{A}$ of the auxiliary model has directed edges only. Its nodes are the noise terms, the values computed in the first stage, the values drawn or computed in the later stages, and the fixed values of the nodes in $Z$, which have no parents. Each other node has edges from the nodes that are used to generate it. The values drawn in the second stage for the same group have a common parent, which is a further noise term, and they also have edges from the values of all nodes of the group in $W\cup Z$. The noise terms drawn in the third stage for the same district $E$ form a single node, which has edges from the values of the nodes in $E\cup\pa(E)$. In $\mathcal{A}_{\underline{X}}$, the edges out of the final values of $X$ are deleted, but not those out of its discarded values.

The graph $\mathcal{A}$ is determined by $\mathcal{P}$, except that a noise term of the first stage may enter more than two equations. Whether $\mathcal{A}_{\underline{X}}$ has the properties (a) and (b) does not depend on this, because a path without colliders contains at most two children of such a noise term, and the nodes to which they belong are joined by a bidirected edge in~$\mathcal{P}$.

\begin{figure}[t]
\centering
\begin{tikzpicture}[causal, x=1.55cm, y=1.35cm, old/.style={draw, semithick, densely dotted, circle, inner sep=0.8pt}, fixed/.style={draw, semithick, rectangle, inner sep=2pt}]
\begin{scope}
\node at (-0.35,1.4) {(a)};
\node (W1) at (0,1) {$W_1$}; \node (Z2) at (1,1) {$Z_2$}; \node (Z1) at (2,1) {$Z_1$}; \node (W2) at (3,1) {$W_2$};
\node (Y) at (0,0) {$Y$}; \node (X2) at (1,0) {$X_2$}; \node (X1) at (3,0) {$X_1$};
\draw[dir] (W1)--(Y); \draw[dir] (W1)--(Z2); \draw[dir] (Z2)--(Z1); \draw[dir] (W2)--(Z1); \draw[dir] (X1)--(Z1);
\draw[dir] (X2)--(Y); \draw[dir] (X1) to[out=205,in=-25] (Y); \draw[bid] (X2)--(Z1);
\end{scope}
\begin{scope}[xshift=7.2cm]
\node at (-0.35,1.4) {(b)};
\node (W1) at (0,1) {$W_1$}; \node[old] (Z2) at (1,1) {$Z_2$}; \node[old] (Z1) at (2,1) {$Z_1$}; \node (W2) at (3,1) {$W_2$};
\node[old] (Xo) at (2,1.85) {$X_1$};
\node (Y) at (0,0) {$Y$}; \node (X2) at (1,0) {$X_2$}; \node (U) at (2,0) {$U$}; \node (X1) at (3,0) {$X_1$};
\draw[dir] (W1)--(Y); \draw[dir] (W1)--(Z2); \draw[dir] (Z2)--(Z1); \draw[dir] (W2)--(Z1); \draw[dir] (Xo)--(Z1);
\draw[dir] (W2)--(X1); \draw[dir] (W2)--(U); \draw[dir] (X1)--(U); \draw[dir] (U)--(X2);
\node[fixed] (z) at (2.5,-0.55) {$z$}; \draw[dir] (z)--(U); \draw[dir] (z)--(X1);
\draw[dir] (X2)--(Y); \draw[dir] (X1) to[out=255,in=-50] (Y);
\end{scope}
\end{tikzpicture}
\caption{A graph that satisfies Conditions 1--4 (a) and the graph $\mathcal{A}$ of its auxiliary model (b). Solid arrows are directed edges, and the dashed arrow is a bidirected edge. Circles mark discarded values, the square stands for the fixed values of $Z_1$ and $Z_2$, and $U$ is the noise term drawn in the third stage. Noise terms that enter only one equation are omitted.}
\label{fig:aux}
\end{figure}
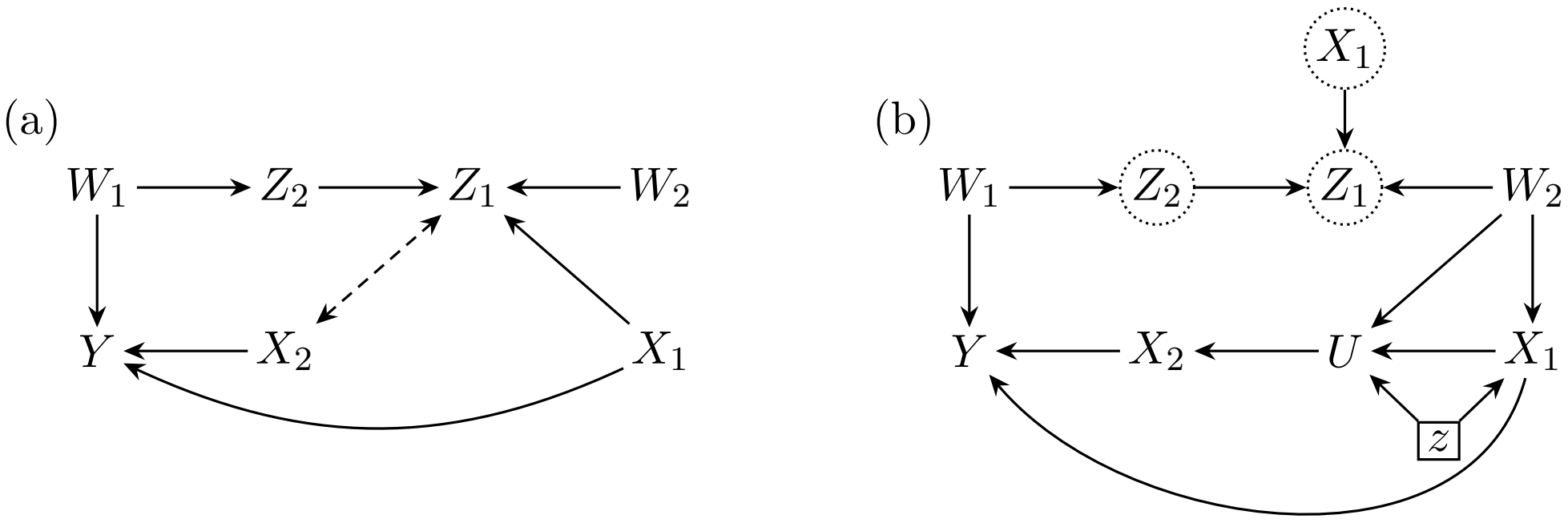

\begin{example}\label{ex:aux}
The graph in Fig.~\ref{fig:aux}(a) has the sets $W=\{W_1,W_2\}$, $Z=\{Z_1,Z_2\}$ and $X=\{X_1,X_2\}$. Here $V=\{W_1,W_2,Z_1,Z_2,X_1\}$ and $T=\{X_2,Y\}$. No bidirected edge joins two nodes of $V$, so each district is a single node. The districts $\{X_1\}$ and $\{Z_1\}$ form a group, because $X_1$ is a parent of $Z_1$. This group has a node in $Z$, so $X_1$ is redrawn.

Figure~\ref{fig:aux}(b) shows the graph $\mathcal{A}$ of the auxiliary model. The first stage gives $W_1$, $W_2$ and the discarded values of $X_1$, $Z_1$ and $Z_2$. In the second stage, $X_1$ is drawn again. Its distribution depends on the fixed value $z$ and on $W_2$, but not on $W_1$, because $W_1$ is not a node of the group. In the third stage, the noise term $U$ that $Z_1$ shares with $X_2$ is drawn again, given $z$, $W_2$ and the new value of $X_1$. In the fourth stage, $X_2$ is computed from $U$, and $Y$ from $W_1$, $X_1$ and $X_2$.

In $\mathcal{A}_{\underline{X}}$, the only edge at $Y$ is $W_1\to Y$. Any longer path from $Y$ passes through $W_1$ and the discarded value of $Z_2$ to the discarded value of $Z_1$, which is a collider if the path continues. So no path without colliders joins the final values of $X$ and $Y$, which is property (a) in Theorem~1. Property (b) holds because $W_1$, the noise term of $Y$, and $X$ are the only parents of $Y$, and $W_1$ has no parent except its noise term.
\end{example}

\subsection{Conclusion}

\begin{lemma}\label{lem:sufficient}
If $\mathcal{A}_{\underline{X}}$ has the properties {\rm (a)} and {\rm (b)} in Theorem~1, then the napkin formula is valid in $\mathcal{G}$.
\end{lemma}

\begin{proof}
By Lemma~\ref{lem:law}, $\phi(y\mid x;z)$ is the conditional density of $Y$ given $X=x$ in the auxiliary model. By (a) and the second rule of the do-calculus, it equals the density of $Y$ in the auxiliary model after the final values of $X$ are set to $x$.

After this intervention, $Y$ is determined by $x$ and by the nodes from which a directed path leads to $Y$ in $\mathcal{A}_{\underline{X}}$. By (b), these nodes include no fixed value, no discarded value of $X$, and no noise term of the second or third stage. In particular, no node of $Y$ is redrawn, because the values drawn in the second stage have a noise term of this stage as a parent. So the nodes in question are noise terms of the first stage, values of nodes in $W\cup Z\cup Y$ computed in the first stage, and values of nodes in $Y\cap T$. Consider the parents of such a value. A parent in $X$ is not a discarded value, so it has the value $x$. A parent in $Z$ is not a fixed value, so it is the value from the first stage. Thus all these nodes follow the same equations, with the same noise terms, as in the original model after $X$ is set to $x$. Hence $Y$ has the density $p\{y\mid\doo(x)\}$, and the formula is valid.
\end{proof}

\section{Conditions 1--4 imply the properties in Theorem 1}\label{sec:implied}

\subsection{Groups with a node in $Z$}

In this section we assume that $\mathcal{P}$ satisfies Conditions 1--4 and show that $\mathcal{A}_{\underline{X}}$ then has the properties (a) and (b) in Theorem~1. The main step shows that values are drawn again only in groups without nodes of $Y$ and without nodes of $W$ that are tied to $Y$.

Let $B\in X\cup Y$ be a node that lies in $V$. By definition of $V$, there is a directed path from $B$ to $W\cup Z$ whose inner nodes are all in $X\cup Y$. We call it a way down from $B$.

\begin{lemma}\label{lem:down}
A way down from a node of $Y$ passes only through nodes of $Y$ and ends in a node of $W$ that is tied to $Y$.
\end{lemma}

\begin{proof}
By Condition~3, no edge leads from $Y$ to $X$, so all inner nodes of the way down are in $Y$. By Condition~1, it does not end in $Z$. So it ends in a node $W_1\in W$. The last edge of the way down, read backwards, is a tie of $W_1$.
\end{proof}

\begin{lemma}\label{lem:pieces}
Let $M$ be a group that has a node in $Z$ and a node in $X\cup Y$. Then no node of $M$ in $W$ is tied to $Y$, and $M$ has no node in $Y$.
\end{lemma}

\begin{proof}
Suppose that a node $W_0\in W$ of $M$ is tied to $Y$. We derive a contradiction. Any two nodes of $E\cup\pa(E)$ are joined by a walk that consists of bidirected edges between nodes of $E$ and, for an end in $\pa(E)$, one directed edge from this end into $E$. Its inner nodes are in $E$ and are colliders. Districts of the same group are connected through nodes of $X\cup Y$. So there is a walk from $W_0$ to $Z$ on which each inner node is either in $X\cup Y$ or a collider in $W$, where we end the walk at its first node in $Z$.

Assume first that an inner node of this walk is in $X\cup Y$, and let $B$ be the first such node after $W_0$. Divide the walk at $B$ into a collider walk $L_1$ between $B$ and $W_0$ and a walk $L_2$ from $Z$ to $B$. We can change $L_2$ such that no inner node in $X\cup Y$ is a collider on it. Indeed, if $C\in X\cup Y$ is a collider on $L_2$, follow a way down from $C$. If it ends in $W$, insert the way down and its reverse, so that its end becomes a collider and $C$ is no longer one. If it ends in $Z$, replace the part of $L_2$ before $C$ by the reverse of the way down.

If the edge of $L_1$ at $B$ is not into its other end, then this other end is not a collider, so it is $W_0$, and $L_1$ is the edge $W_0\to B$. By Condition~3, $B\notin X$. So $B\in Y$. Extend $L_2$ by a way down from $B$. By Lemma~\ref{lem:down}, it ends in a tied node $W_1$, and the extended walk shows that $W_1$ is linked to $Z$. The last edge of the way down is a collider walk from $Y$ into $W_1$, which contradicts Condition~4.

Otherwise, the edge of $L_1$ at $B$ is into the next node $C\in W$. Extend $L_2$ by this edge. If $B$ is a collider on the extended walk, use a way down from $B$ as before. The result shows that $C$ is linked to $Z$. Now $C$ is an inner node of $L_1$, or $C=W_0$ and the last edge of $L_1$ is into $W_0$. Both contradict Condition~4.

Assume now that no inner node of the walk from $W_0$ to $Z$ is in $X\cup Y$. Then the walk lies in $E\cup\pa(E)$ for one district $E\in M$, and its inner nodes are in $E$. Let $F$ be the largest subset of $E\setminus(X\cup Y)$ that contains the nodes of the walk that are in $E$ and whose nodes are joined by paths of bidirected edges within $F$. As $M$ has a node in $X\cup Y$, the set $E\cup\pa(E)$ contains such a node. If one of them is in $E$, then some node $B\in E\cap(X\cup Y)$ is joined to $F$ by a bidirected edge. Otherwise $F=E$, and some $B\in X\cup Y$ is a parent of a node in $F$. In both cases, an edge leads from $B$ into $F$. The end of the walk in $Z$ is in $F$ or is a parent of a node in $F$. So every node of $F$ in $W$ is linked to $Z$ by a walk through $F$, which we let start at its last node in $Z$. If $W_0\in F$, there is a collider walk from $B$ through $F$ into $W_0$, and $W_0$ is linked. If $W_0\notin F$, then $W_0$ is a parent of a node in $F$, and there is a collider walk from $B$ to $W_0$ whose inner nodes are in $F$. There is at least one inner node, and each inner node is in $Z$ or is linked to $Z$. Both contradict Condition~4. This proves the first claim.

For the second claim, suppose that $M$ has a node $B\in Y$. By Lemma~\ref{lem:down}, a way down from $B$ ends in a tied node $W_1$. Consecutive nodes of the way down belong to a common group, so $W_1$ is a node of $M$. This contradicts the first claim.
\end{proof}

\subsection{The graph of the auxiliary model}

Consider a path without colliders in $\mathcal{A}_{\underline{X}}$ on which every noise term between two nodes comes from the first stage. It gives a walk without colliders in $\mathcal{P}$, if we replace each of these noise terms by a bidirected edge, and each value by the node to which it belongs. We call it the corresponding walk.

\begin{lemma}\label{lem:graph}
The graph $\mathcal{A}_{\underline{X}}$ has the following properties.
{\rm (a)} No directed path leads to a final value of $Y$ from a fixed value or from a noise term drawn in the second or third stage.
{\rm (b)} If a path without colliders joins the value of a node $W_0\in W$ and a final value of $Y$, then the corresponding walk in $\mathcal{P}$ is a tie of $W_0$.
{\rm (c)} There is no directed path from a discarded value of $X$ to a final value of $Y$.
{\rm (d)} No path without colliders joins a final value of $X$ and a final value of $Y$.
\end{lemma}

\begin{proof}
A redrawn node is in a group with a node in $Z$, so it is in $X$ by Lemma~\ref{lem:pieces}. Hence every final value of $Y$ is kept or in $T$. The children of a discarded value are in $W$ or are discarded. Indeed, let $A$ be a child, in $V$, of a node of $Z$ or of a redrawn node. Then the group that contains the district of $A$ has a node in $Z$, so $A$ is not kept. For the same reason, a noise term of the first stage that enters the equation of a discarded value enters otherwise only equations of nodes in $W$ or of discarded values, because nodes in $T$ use the terms from the third stage instead.

We first prove (a). By Condition~1, no node of $Z$ is a parent of a node in $Y$. Suppose that a node $Y_0\in Y\cap T$ shares a noise term with a node $C$ of a district $E$ in a group $M$ with a node in $Z$. Then $Y_0\leftrightarrow C$. By Condition~3, $C\notin X$. By Lemma~\ref{lem:pieces}, $C\notin Y$. By Condition~1, $C\notin Z$. So $C\in W$, and $C$ is tied by the edge $C\leftrightarrow Y_0$. By Lemma~\ref{lem:pieces}, $M$ has no node in $X\cup Y$. So $M$ consists of $E$ alone, and $E\subseteq W\cup Z$ contains a node of $Z$ or a child of one. Hence there is a walk from $Y_0$ through $E$ to $Z$ whose inner nodes are colliders in $W$, which contradicts Condition~1. So $Y_0$ uses no noise term from the third stage. Hence all children of the noise terms of the second and third stages are final values of $X$, which have no children in $\mathcal{A}_{\underline{X}}$. The children of a fixed value are redrawn nodes, noise terms of the third stage, and nodes in $T$ with a parent in $Z$. The redrawn nodes are in $X$, and so are these nodes in $T$, by Condition~1. This proves (a).

All paths from now on are paths in $\mathcal{A}_{\underline{X}}$. To prove (b), consider such a path. Final values of $X$ have no children in this graph, so they are not inner nodes of the path. Noise terms of the second and third stages have only children in $X$, so they are not inner nodes either. The path contains no fixed value, because a fixed value has no parents, so a directed path would lead from it to $Y$, which contradicts (a). Hence, after its last node in $W$, the path contains only values of $Y$ and noise terms of the first stage, because discarded values are adjacent only to $W$, to other discarded values, and to noise terms that do not enter the equations of kept nodes or nodes in $T$. In particular, it contains no node of $X$ there. Now consider two consecutive nodes $W_i$ and $W_{i+1}$ of $W$ on the path, where $W_{i+1}$ is closer to $Y$, and suppose, by induction from the end of the path, that $W_{i+1}$ is tied. If a node of $X$ lies between them, it is a discarded value $X_1$, and all values between them are discarded. If none of them were in $Z$, all of them would be in $X$ and in the same group $M$ as $X_1$, because adjacent nodes share this group, and $W_{i+1}$ would be a node of $M$. As $X_1$ is redrawn, $M$ has a node in $Z$. So Lemma~\ref{lem:pieces} would imply that $W_{i+1}$ is not tied, a contradiction. This proves (b).

To prove (c), suppose that there is such a directed path. Let $X_1$ be its last discarded value of $X$, and $A$ the next node. All later nodes on the path are outside $X$. If $A\in Z$, the path contradicts Condition~2. There are no discarded values of $Y$. So $A\in W$, and $A$ is tied by (b). But $A$ is a node of the group of $X_1$, which has a node in $Z$. This contradicts Lemma~\ref{lem:pieces}.

To prove (d), suppose that there is such a path, between a final value of $X_0\in X$ and a final value of $Y_0\in Y$. Its first edge is into $X_0$.

If $X_0$ is redrawn, then the next node is not the common noise term of the second stage, because the other children of this term have no children. It is not a fixed value by (a). So it is a node $W_0\in W$ of the group of $X_0$. By (b), $W_0$ is tied, which contradicts Lemma~\ref{lem:pieces}.

If $X_0$ is kept or in $T$, and the next node is a value, then this value is a parent of $X_0$ in $W\cup Y$, because it is not a fixed value by (a). If it is in $Y$, this contradicts Condition~3. If it is in $W$, it is tied by (b), which contradicts Condition~3 as well.

If the next node is a noise term of the first stage, let $C$ be the node after it, so that $X_0\leftrightarrow C$ in $\mathcal{P}$. The term does not enter the equation of a discarded value. By Condition~3, $C\notin Y$. If $C\in X$, it has no children, so the path cannot continue. So $C\in W$. As $C$ is not a collider, the path leaves $C$ by an edge out of $C$. By (b), this gives a tie of $C$ that starts with an edge out of $C$, which contradicts Condition~3.

If the next node consists of noise terms of the third stage, drawn for a district $E$ in a group $M$ with a node in $Z$, then $X_0\in T$, and $X_0$ is joined to a node of $E$ by a bidirected edge. The other children of these noise terms are in $X$ and have no children. So the path continues with a parent of the noise terms. This parent is not a fixed value by (a). It is not in $X\cup Y$, because redrawn nodes are in $X$ and the final values of $X$ have no children in $\mathcal{A}_{\underline{X}}$. So it is a node $W_0\in W\cap\{E\cup\pa(E)\}$. By (b), $W_0$ is tied. By Lemma~\ref{lem:pieces}, $M$ has no node in $X\cup Y$. So $M$ consists of $E$ alone, and $E\subseteq W\cup Z$ contains a node of $Z$ or a child of one. This contradicts Condition~4 by the last argument for the first claim in the proof of Lemma~\ref{lem:pieces}, with $F=E$ and $B=X_0$.
\end{proof}

By Lemma~\ref{lem:graph}(d), $\mathcal{A}_{\underline{X}}$ has property (a) in Theorem~1. By Lemma~\ref{lem:graph}(a) and~(c), it has property (b).

\section{Models for the proof of necessity}\label{sec:tools}

\subsection{Reduction to smaller graphs}

The proof of necessity shows that a violation of any condition leads to a causal model of $\mathcal{G}$ in which the formula fails. The following lemma allows us to construct this model on a smaller graph, in which each visit of a walk to a node of $\mathcal{P}$ is a separate node.

\begin{lemma}\label{lem:unfold}
Let $\mathcal{H}$ be a graph whose nodes are divided into sets $W$, $Z$, $X$ and $Y$. Suppose that each node of $\mathcal{H}$ is a copy of a node of $\mathcal{P}$ in the set of the same name, and that each edge of $\mathcal{H}$ is a copy of an edge of $\mathcal{P}$. This means that if $\mathcal{H}$ contains $A'\to B'$ or $A'\leftrightarrow B'$, where $A'$ and $B'$ are copies of $A$ and $B$, then $\mathcal{P}$ contains $A\to B$ or $A\leftrightarrow B$, respectively. A node of $\mathcal{P}$ may have several copies or none. Replace each bidirected edge of $\mathcal{H}$ by an unobserved common parent, and suppose that the napkin formula fails in some causal model with this graph in which all variables have finitely many values and the observed variables have a positive joint density. Then the napkin formula is not valid in $\mathcal{G}$.
\end{lemma}

\begin{proof}
We first define a causal model for $\mathcal{P}$, in which each bidirected edge is again replaced by an unobserved common parent. Each node $A$ of $\mathcal{P}$ is a vector with one component for each copy of $A$ in $\mathcal{H}$, and with a single independent component with two equally likely values if there is no copy. Likewise, the unobserved common parent for a bidirected edge of $\mathcal{P}$ is a vector with one component for each copy of the edge. Each component is generated as in the model for $\mathcal{H}$. This is possible because the parents of a copy are copies of the parents. In this model, all quantities in the formula, and $p\{y\mid\doo(x)\}$, are the same as in the model for $\mathcal{H}$, apart from the independent components, which have no influence. So the formula fails. If some conditional probabilities are zero, we change them by small amounts. As the observed variables have positive probabilities, the formula depends continuously on the conditional probabilities, so it still fails.

Now let $\mathcal{D}$ be any acyclic graph with directed edges only whose latent projection onto the observed variables is $\mathcal{G}$. Then $\mathcal{D}(R)=\mathcal{P}$. So for each edge $e$ of $\mathcal{P}$ we can choose a path $\pi_e$ of $\mathcal{D}$ from which $e$ arises. If $e$ is $A\to B$, then $\pi_e$ is a directed path from $A$ to $B$. If $e$ is $A\leftrightarrow B$, then $\pi_e$ consists of two directed paths, to $A$ and to $B$, from a common node $S_e$. All inner nodes of $\pi_e$, and in particular $S_e$, are outside $R$.

Let every node $C$ of $\mathcal{D}$ outside $R$ be a vector with one component for each edge $e$ such that $C$ is on $\pi_e$, and with a single uniformly distributed component with two values if there is no such edge. If $e$ is $A\to B$, the first inner node of $\pi_e$ holds, in its component for $e$, a copy of $A$, and each later inner node holds a copy of the component for $e$ of its predecessor. If $e$ is $A\leftrightarrow B$, the component for $e$ of $S_e$ has the distribution of the unobserved common parent for $e$ in the model for $\mathcal{P}$, and it is copied along both directed paths in the same way. Each node $B$ in $R$ is generated with the conditional probabilities of the model for $\mathcal{P}$, where the value of the parent that belongs to $e$ is replaced by the component for $e$ of the last node before $B$ on $\pi_e$, or by $A$ itself if $\pi_e$ is a single edge $A\to B$.

If all copies are exact, the variables in $R$ have the same distribution as in the model for $\mathcal{P}$, and the same holds after an intervention on $X$. Let $0<\varepsilon<1$, and let each copy instead be exact with probability $1-\varepsilon$ and drawn uniformly at random otherwise. Then all conditional probabilities are positive, so this is a causal model of $\mathcal{G}$. As $\varepsilon\to0$, the distributions of $R$ before and after an intervention on $X$ converge to those of the model for $\mathcal{P}$. So the formula still fails at some $x$, $y$ and $z$ if $\varepsilon$ is small, and these values have positive probability. Hence the formula is not valid in $\mathcal{G}$.
\end{proof}

Because of this lemma, we can follow walks in $\mathcal{P}$ and treat each visit to a node as a separate copy. We write the copies with the same letters as the nodes. The graphs $\mathcal{H}$ below contain no cycles, even if directions are ignored. The proof of the lemma applies to every graph $\mathcal{D}$ whose latent projection onto the observed variables is $\mathcal{G}$. So the conditions remain necessary if the graph that includes the unobserved variables is known, and also if only causal models with finitely many values are considered.

\subsection{Walks without colliders and groups of colliders}

All variables in the models for $\mathcal{H}$ take the values $1$ and $-1$. Let $0<\rho<1$ be a fixed number. A walk without colliders in $\mathcal{H}$ is modelled as follows. One of its nodes has no edge into it from within the walk, or its two topmost nodes are joined by a bidirected edge and have no other edge into them. In the second case, one of these two nodes is equal to the unobserved common parent and plays the role of the first. This node is uniformly distributed, and each further node $B$ next to a node $A$ closer to it satisfies $p(b\mid a)=(1+\rho ab)/2$. On such a walk every node is uniformly distributed, the joint probability is proportional to the product of the factors $1+\rho ab$ over the edges, and two nodes at distance $k$ have the joint probability $(1+\rho^k ab)/4$.

Colliders are treated together. A cluster is a set $C$ of nodes in $W\cup Z$ that are joined to each other by bidirected edges forming a tree. In addition, there may be causes $A_1,\ldots,A_r$, which are nodes outside $C$, each joined by one edge into $C$ to one node of $C$. If this edge is bidirected, we require that $A_i$ has no other edge into it. For a subset $C'$ of $C$, let $m(C')$ be the product of the values of its nodes.

\begin{lemma}\label{lem:group}
Let $C_1,\ldots,C_s$ be subsets of $C$, any two of which intersect, such that the nodes of each $C_j$ are joined by paths of bidirected edges within $C_j$. For each $j$, let $f_j$ be a product of causes whose edges lead to nodes in $C_j$, or $f_j=1$, and let $\kappa_j$ be a real number. For all sufficiently small $\eta>0$, there is a model in which the cluster has the conditional probability
\[
p(c\mid a_1,\ldots,a_r)=2^{-|C|}\Bigl\{1+\eta\sum_{j=1}^s\kappa_j\,f_j\,m(C_j)\Bigr\}.
\]
\end{lemma}

\begin{proof}
For a cause $A_i$ with a bidirected edge, let the unobserved common parent be equal to $A_i$. So each node in $C$ can use the values of its causes. Let the unobserved common parent of each bidirected edge within $C$ consist of $s$ independent components with values $1$ and $-1$, one for each $j$, each uniformly distributed. For a node $B\in C_j$, let $h_{B,j}$ be a number $\delta_{B,j}$ times the product of the $j$th components of all edges within $C_j$ at $B$ and of all factors of $f_j$ whose edges lead to $B$. For $B\notin C_j$, let $h_{B,j}=0$. Given its parents, let $B$ have the value $b$ with probability $(1+b\sum_jh_{B,j})/2$, which is positive if the numbers $\delta_{B,j}$ are small. Then the probability of $c$ is $2^{-|C|}$ times the expectation of $\prod_{B\in C}(1+b\sum_jh_{B,j})$ over the components of the edges within $C$. Expand this product. A term selects a subset $C'$ of $C$ and for each $B\in C'$ an index $j$ with $B\in C_j$. Its expectation is zero unless each component occurs an even number of times. If $B$ with the index $j$ is selected, the $j$th component of an edge from $B$ to another node $B'$ in $C_j$ occurs a second time only if $B'$ is selected with the same index $j$. As the nodes of $C_j$ are joined by paths within $C_j$, all of them must be selected with the index $j$. As the sets $C_j$ intersect, at most one index can occur. So the expectation is $1+\sum_j\bigl(\prod_{B\in C_j}\delta_{B,j}\bigr)f_j\,m(C_j)$, and the numbers $\delta_{B,j}$ can be chosen such that the products equal $\eta\kappa_j$.
\end{proof}

We call $\sum_j\kappa_jf_jm(C_j)$ the sum of the cluster. If all sets $C_j$ are equal to $C$, the cluster enters all calculations only through $m=m(C)$, and the values $m=\pm1$ are used in place of $c$. We repeatedly use the identity
\begin{equation}\label{eq:identity}
\frac12\sum_{m=\pm1}\frac{(1+m\alpha)(1+m\beta)}{1+m\delta}=1+\frac{(\alpha-\delta)(\beta-\delta)}{1-\delta^2}\quad(|\delta|<1).
\end{equation}
In its applications, $(1+m\alpha)/2$ is the probability of $m$ that comes from $p(w)$, and $(1+m\beta)/(1+m\delta)$ comes from $p(x,y\mid z,w)$ by Bayes' theorem. We also use two facts about functions $f(s,t)$ of $s,t\in\{1,-1\}$, regarded as $2\times2$ matrices. First, if $f(s,t)=1+s(\kappa_0+\kappa t)$, its determinant is $\pm4\kappa$. Second, $f(s,t)=1+\kappa(s-s_0)(t-t_0)$ has the determinant $\pm4\kappa$.

\subsection{Ties}

Let a tie lead from $W_0$ through $W_1,\ldots,W_k$, in this order, to $Y_0$, where $Y_0$ is the only node of $Y$ on it and $W_k$ and $Y_0$ are joined by an edge. Consider the model of this walk without colliders, and fix the values of all nodes of $Z$ and $X$ on it. Let
\[
K(w_0,y_0)=\sum_{w_1,\ldots,w_k}p(w_0,\ldots,w_k)\,p(x,y_0\mid z,w_0,\ldots,w_k),
\]
where $x$ and $z$ refer to the nodes on the tie.

\begin{lemma}\label{lem:tie}
The matrix $K$ has a nonzero determinant.
\end{lemma}

\begin{proof}
The factor $p(w_0,\ldots,w_k)$ is the product of $p(w_0)$ and the factors $(1+\rho^{n_i}w_{i-1}w_i)/2$, where $n_i$ is the distance of $W_{i-1}$ and $W_i$ on the tie. Suppose that nodes of $X$ lie between $W_{i-1}$ and $W_i$. Then nodes of $Z$ lie there as well. Given $z$, the nodes of $X$ before the first of them depend only on $w_{i-1}$, those after the last of them depend only on $w_i$, and the others depend on neither. So the conditional probability of the fixed value of these nodes is a positive function of $w_{i-1}$ times a positive function of $w_i$. Hence $K$ is a product of matrices of the form $(1+\rho^nst)/2$, which have nonzero determinants, and of diagonal matrices with positive entries.
\end{proof}

Suppose that a model consists of a tie of $W_0$ and further nodes that are attached at $W_0$ only, and that $X_1$ is one of these nodes. Then the function $q_z$, for fixed values of the other nodes in $X$ and of $Z$, has the form
\[
q_z(x_1,y_0)=\sum_{w_0}Q(x_1,w_0)\,K(w_0,y_0)
\]
up to a positive factor. If $Q$ has a nonzero determinant, so does $q_z$, and $\phi(y_0\mid x_1;z)$ depends on $x_1$. If $X_1$ is not connected to $Y_0$ by a directed path from $X_1$ in $\mathcal{H}$, then $p\{y_0\mid\doo(x)\}$ does not depend on $x_1$, and the formula fails. We refer to this as the matrix argument. It also applies if two suitable values of several nodes in $X$ take the place of the two values of $X_1$.

\subsection{Chains from $Z$ to $X$}

Let a walk lead from $Z_0\in Z$ to $X_1\in X$ such that each inner node is a collider in $W$ or a node of $X$ that is not a collider. We call it a chain. Let $N_0=Z_0,N_1,\ldots,N_r=X_1$ be the nodes on it that are not colliders, in this order. Between $N_{i-1}$ and $N_i$ there is a single edge or a cluster. For a single edge, let $\theta_i=\rho$. For a cluster with the product $m_i$, choose the model of Lemma~\ref{lem:group} with the sum $n_{i-1}n_im_i$, and let $\theta_i=\eta m_i$. Let $c$ denote the values of all clusters, and let $\Theta=\theta_1\cdots\theta_r$. The variables $N_0,\ldots,N_r$ and $c$ have a joint probability proportional to $\prod_i(1+\theta_in_{i-1}n_i)$. So $c$ is uniformly distributed and independent of $Z_0$, and
\begin{equation}\label{eq:chain}
E(X_1\mid c)=0,\quad E(X_1\mid z_0,c)=z_0\Theta,\quad p(x\mid z_0,c)=2^{-r}\prod_{i=1}^r(1+\theta_in_{i-1}n_i),
\end{equation}
where $x=(n_1,\ldots,n_r)$. The number $\Theta^2<1$ does not depend on $c$. Let
\begin{equation}\label{eq:PQ}
P_0(x)=\sum_cp(c)\,p(x\mid z_0,c),\quad P_1(x)=\sum_cp(c)\,p(x\mid z_0,c)\,\Theta .
\end{equation}
Averaging over $m_i=\pm1$ replaces the factor $(1+\theta_in_{i-1}n_i)\theta_i$ of a cluster by $\eta^2n_{i-1}n_i$, and the factor of a single edge is $(1+\rho n_{i-1}n_i)\rho$. So $P_1(x)\neq0$ for all $x$.

\section{Violations of Conditions 1, 2 and 3}\label{sec:first}

\begin{lemma}\label{lem:v1}
The napkin formula is not valid in $\mathcal{G}$ if Condition~1 fails, if $\mathcal{P}$ contains an edge between $X$ and $Y$ that is into $X$, or if $\mathcal{P}$ contains a chain from $Z_0\in Z$ to $X_1\in X$ and a directed path $X_1\to Y_1\to\cdots\to Y_k\to W_1$ with $k\geq1$, $Y_1,\ldots,Y_k\in Y$ and $W_1\in W$.
\end{lemma}

\begin{proof}
If Condition~1 fails, there is a walk between $Y$ and $Z$ in $\mathcal{P}_{\underline{X}}$ on which the colliders are in $W$ and the other inner nodes are not. Shorten it such that no inner node is in $Y\cup Z$. An inner node in $X$ would be a collider, because no edge is out of it, but colliders are in $W$. So all inner nodes are colliders in $W$. Let $\mathcal{H}$ consist of this walk, from $Y_0$ to $Z_0$, and an unconnected node $X_1$. Then $p\{y_0\mid\doo(x)\}=1/2$. If the walk is a single edge, $\phi=(1+\rho y_0z_0)/2$. Otherwise its inner nodes form a cluster. Choose the sum $(y_0+z_0)m$. By \eqref{eq:identity} with $\alpha=0$, $\beta=\eta(y_0+z_0)$ and $\delta=\eta z_0$, we get $\phi=\{1-\eta^2y_0z_0/(1-\eta^2)\}/2$. In both cases the formula fails.

If an edge between $X_1\in X$ and $Y_0\in Y$ is into $X_1$, let $\mathcal{H}$ consist of this edge. Then $\phi=(1+\rho x_1y_0)/2$, but $p\{y_0\mid\doo(x_1)\}=1/2$.

For the last structure, let $\mathcal{H}$ consist of the chain and the directed path. We consider only $Y_k$ and sum over the other nodes in $Y$. We have $p(y_k\mid x)=p(y_k\mid x_1)=(1+\rho^kx_1y_k)/2=p\{y_k\mid\doo(x)\}$. By \eqref{eq:chain}, $W_1$ is uniformly distributed given $c$, and $E(W_1\mid z_0,c)=\rho^{k+1}z_0\Theta$. We denote this number by $\delta$, and $\delta^2$ does not depend on $c$. By \eqref{eq:identity} with $\alpha=0$ and $\beta=\rho y_k$,
\begin{align*}
q_z(x,y_k)&=p(y_k\mid x_1)\sum_cp(c)\,p(x\mid z_0,c)\Bigl\{1-\frac{\delta(\rho y_k-\delta)}{1-\delta^2}\Bigr\}\\
&=p(y_k\mid x_1)\Bigl\{\lambda(x)-\frac{\rho^{k+2}z_0P_1(x)}{1-\delta^2}\,y_k\Bigr\}
\end{align*}
for some $\lambda(x)$. As $P_1(x)\neq0$, the last factor depends on $y_k$, so $\phi(y_k\mid x;z)\neq p(y_k\mid x_1)$.
\end{proof}

From now on, we assume that $\mathcal{P}$ contains none of the structures in Lemma~\ref{lem:v1}. This has the following consequence.

\begin{lemma}\label{lem:clean}
If $W_0$ has a tie, the part of the tie from $W_0$ to its first node in $Y$ is also a tie. In this part, the last node of $W$ and the node of $Y$ are joined by an edge.
\end{lemma}

\begin{proof}
Let $Y_0$ be the first node in $Y$, and $W_i$ the last node of $W$ before it. Suppose that a node of $X$ lies between $W_i$ and $Y_0$, and let $X_1$ be the last one. No node of $Z$ lies between $X_1$ and $Y_0$, because the last of them would be joined to $Y_0$ by an edge, which contradicts Condition~1. So $X_1$ and $Y_0$ are joined by an edge, and it is $X_1\to Y_0$. As $Y_0$ is not a collider, the tie continues with an edge out of $Y_0$ if it does not end there, and the same holds for the following nodes in $Y$. No such edge leads into $X$, by assumption, or into $Z$, by Condition~1. If the tie ended in $Y$ before reaching $W$ again, property (a) of a tie would be violated. So the tie contains $X_1\to Y_0\to\cdots\to W_{i+1}$ with inner nodes in $Y$. By property (b), a node of $Z$ lies between $W_i$ and $W_{i+1}$, and hence before $X_1$. Let $Z_0$ be the last one. Between $Z_0$ and $X_1$, there are only nodes of $X$. So this part of the tie is a chain, and we have the last structure of Lemma~\ref{lem:v1}, a contradiction. Hence no node of $X$ lies between $W_i$ and $Y_0$, and the part up to $Y_0$ is a tie. If a node of $Z$ were between $W_i$ and $Y_0$, the last one would be joined to $Y_0$, which contradicts Condition~1.
\end{proof}

All ties below are of this form, so Lemma~\ref{lem:tie} applies.

\begin{lemma}\label{lem:v2}
The napkin formula is not valid in $\mathcal{G}$ if Condition~2 or Condition~3 fails.
\end{lemma}

\begin{proof}
If Condition~2 fails, then $\mathcal{P}$ contains a directed path $X_1\to Z_1\to\cdots\to Y_0$ without a further node in $X$. End it at its first node in $Y$, and let $\mathcal{H}$ consist of this path, of length $k$. Then $p\{y_0\mid\doo(x_1)\}=(1+\rho^kx_1y_0)/2$ depends on $x_1$. But $X_1$ is independent of all other nodes given $Z_1$. So $q_z(x_1,y_0)=p(x_1\mid z_1)\,g(z,y_0)$ for some function $g$, and $\phi$ does not depend on $x_1$.

If Condition~3 fails, then a node $X_1$ is joined to a tied node $W_0$ by an edge into $X_1$, and $W_0$ is not a collider where this edge meets the tie, since the first sentence of Condition~3 holds by assumption. Let $\mathcal{H}$ consist of the edge and the tie. Then the matrix argument applies with $Q(x_1,w_0)=(1+\rho x_1w_0)/2$.
\end{proof}

\section{Violations of Condition 4}\label{sec:last}

\subsection{A standard form}

We now assume in addition that Conditions 2 and 3 hold. Suppose that Condition~4 is violated by a collider walk $L$ from $B\in X\cup Y$ to a tied node $W_0$.

\begin{lemma}\label{lem:standard}
There is a violation of Condition~4 in which the collider walk $L$ starts at a node $X_1\in X$ and has one of the following properties.
{\rm (a)} An inner node of $L$ is in $Z$.
{\rm (b)} No inner node of $L$ is in $Z$. An inner node of $L$, or $W_0$ if the last edge of $L$ is into $W_0$, is linked to $Z$ by a walk whose inner nodes are all in $W$.
{\rm (c)} No inner node of $L$ is in $Z$. There is a chain from $Z$ to $X_1$, and $X_1$ is not a collider if this chain is continued by the first edge of $L$. This first edge is into its other end.
\end{lemma}

\begin{proof}
Suppose that an inner node of $L$ is in $Z$. Then $B\notin Y$, since the part of $L$ up to the first node in $Z$ would contradict Condition~1. This is~(a). Otherwise, let $C\in W$ be an inner node of $L$, or $C=W_0$ if the last edge of $L$ is into $W_0$, such that $C$ is linked to $Z$ by a walk $J$. If $J$ has no inner node in $X\cup Y$, then $B\notin Y$, since $J$ and the part of $L$ from $C$ to $B$ would contradict Condition~1. This is~(b). If the inner nodes of $J$ in $X\cup Y$ are all in $X$ and there is at least one, let $X_1$ be the last of them. Replace the part of $L$ from $B$ to $C$ by the part of $J$ from $X_1$ to $C$. This gives~(c).

It remains to consider the case that $J$ has an inner node in $Y$. Let $Y_1$ be the first one, seen from $Z$. By Condition~1, a node of $X$ lies before it. Let $X_1$ be the last such node before $Y_1$. If $X_1$ and $Y_1$ are joined by an edge, it is $X_1\to Y_1$. As $Y_1$ and the following nodes in $Y$ are not colliders, $J$ continues with a directed path through $Y$, which can lead neither to $X$ nor to $Z$, so it leads to $W$. This is the last structure of Lemma~\ref{lem:v1}, a contradiction. So there are colliders in $W$ between $X_1$ and $Y_1$. Let $C'$ be the last of them. It is tied to $Y$ by the edge between $C'$ and $Y_1$. The part of $J$ from $X_1$ to $C'$ is a collider walk into $C'$. So~(c) holds with this walk as $L$ and with $C'$ as $W_0$.
\end{proof}

Next, consider the place where $L$ meets a tie $U$ of $W_0$. Suppose that $W_0$ is a collider there, and let $A$ be the second node of $U$. If $A\in W$, extend $L$ by the edge between $W_0$ and $A$, and replace $W_0$ by $A$. The rest of $U$ is a tie of $A$, and the old $W_0$ is now an inner node of $L$. The properties in Lemma~\ref{lem:standard} are preserved. As $U$ becomes shorter, we can repeat this until either $W_0$ is not a collider or $A\notin W$. This leaves four cases. Either $W_0$ is a collider and $A$ is in $Z$, in $X$ or in $Y$, or $W_0$ is not a collider.

\subsection{A chain followed by a directed path to $Y$}

In three places below, we find a directed path from $X$ to $Y$ in a tie. We treat this situation first.

\begin{lemma}\label{lem:case0}
The napkin formula is not valid in $\mathcal{G}$ if $\mathcal{P}$ contains a chain from $Z_0\in Z$ to $X_1\in X$ and a directed path $X_1\to W_1\to\cdots\to Y_0$ with $W_1\in W$ and $Y_0\in Y$, without further nodes of $X$, on which $Y_0$ is the only node of $Y$ and is joined to the last node of $W$. This is the case if a tie contains a node $X_2\in X$ and a directed path from $X_2$ to $Y$.
\end{lemma}

\begin{proof}
We first prove the second claim. Let $X_1$ be the last node of $X$ on the directed path from $X_2$ to $Y$. By Condition~2 and property (a) of a tie, the next node $W_1$ is in $W$. By property (b), a node of $Z$ lies between the previous node of $W$ and $W_1$, and hence before $X_1$. Let $Z_0$ be the last one. Between $Z_0$ and $X_1$, there are only nodes of $X$, so this part of the tie is a chain.

Now let $\mathcal{H}$ consist of the chain and the directed path. Here $p(w_1\mid x_1)=(1+\rho w_1x_1)/2$, and $W_1$ is uniformly distributed given $c$. Let $Q(x,w_1)$ be the sum of $p(w_1,c)\,p(x\mid z_0,w_1,c)$ over $c$. Then
\[
Q(x,w_1)=\frac12\sum_cp(c)\,p(x\mid z_0,c)\,\frac{1+\rho w_1x_1}{1+\rho w_1z_0\Theta}
=\frac12(1+\rho w_1x_1)\,\frac{P_0(x)-\rho w_1z_0P_1(x)}{1-\rho^2\Theta^2}.
\]
Since the path from $W_1$ to $Y_0$ contains no node of $X$ and its last node of $W$ is joined to $Y_0$, we have $q_z(x,y_0)=\sum_{w_1}Q(x,w_1)\,t(y_0\mid w_1)$, where $t(y_0\mid w_1)=(1+\rho^ky_0w_1)/2$ and $k$ is the distance of $W_1$ and $Y_0$. Moreover, $p\{y_0\mid\doo(x)\}=\sum_{w_1}t(y_0\mid w_1)(1+\rho w_1x_1)/2$. As the matrix $t$ has a nonzero determinant, the formula can be correct only if $Q(x,w_1)$ is proportional to $1+\rho w_1x_1$ as a function of $w_1$. This is not the case, because $P_1(x)\neq0$.
\end{proof}

\subsection{The walk and the tie meet in a collider}

\begin{lemma}\label{lem:collider}
The napkin formula is not valid in $\mathcal{G}$ if $W_0$ is a collider where $L$ and $U$ meet.
\end{lemma}

\begin{proof}
Suppose first that $A\in Z$. By Lemma~\ref{lem:clean}, $U$ contains a node of $W$ after $A$. Let $W_1$ be the first one. Let $\mathcal{H}$ consist of $L$, the edge between $W_0$ and $A$, and the rest of $U$. The inner nodes of $L$ and $W_0$ form a cluster $C$ with the causes $X_1$ and $A$. We have $E(A\mid w_1)=\gamma w_1$, where $\gamma$ is a power of $\rho$. The nodes of $X$ between $A$ and $W_1$ contribute a positive function of $w_1$, as in the proof of Lemma~\ref{lem:tie}. So the matrix argument applies to $W_1$ and its tie if the cluster contributes a function of $x_1$ and $w_1$ with a nonzero determinant.

If $L$ has no inner node in $Z$, choose the sum $(x_1+a)m$. By \eqref{eq:identity} with $\alpha=\eta\gamma w_1$, $\beta=\eta(x_1+a)$ and $\delta=\eta a$, the cluster contributes a positive constant times
\[
1+\frac{\eta^2(\gamma w_1-a)x_1}{1-\eta^2},
\]
which has a nonzero determinant.

If $L$ has inner nodes in $Z$, fix their values at $1$. Let $C_2$ consist of the nodes of $C$ after the last node of $Z$ on $L$, so $W_0\in C_2$. Choose the sum $(1+x_1)\,m(C)+a\,m(C_2)$. Let $m_2=m(C_2)$, and let $m_1$ be the product of the values of the nodes in $W$ before the last node of $Z$ on $L$, with $m_1=1$ if there are none. Then $m(C)=m_1m_2$ at the chosen values. Summing over the nodes in $Z$ shows that the distribution of the nodes of $C$ in $W$ given $w_1$ is proportional to $1+\eta\gamma w_1m_2$. So the cluster contributes a positive constant times
\[
E\Bigl\{(1+\eta\gamma w_1m_2)\Bigl(1+\frac{\eta x_1m_1m_2}{1+\eta \Delta}\Bigr)\Bigr\},\quad \Delta=m_2(m_1+a),
\]
where the expectation is over independent uniform $m_2$ and $m_1$, or over $m_2$ alone if $m_1=1$ is constant. This equals $1+x_1(\kappa_0+\kappa w_1)$ with $\kappa=\eta^2\gamma\,E\{m_1/(1+\eta \Delta)\}$. If $m_1=1$ is constant, then $\kappa=\eta^2\gamma\{1+O(\eta)\}$. Otherwise, expand $1/(1+\eta \Delta)$ in powers of $\eta$. We have $E(m_1)=0$, $E(m_1\Delta)=0$, $E(m_1\Delta^2)=E\{m_1(2+2am_1)\}=2a$ and $E(m_1\Delta^3)=0$. So $\kappa=2a\gamma\eta^4+O(\eta^6)$. In both cases $\kappa\neq0$ for small $\eta$, so the determinant is nonzero.

Suppose next that $A\in X$. The node $A$ is not a collider on $U$. If $U$ leaves $A$ by an edge out of $A$, then the rest of $U$ is a directed path from $A$ to $Y$, and Lemma~\ref{lem:case0} applies. Otherwise, the next edge of $U$ is into $A$, and the first is $W_0\leftarrow A$. By properties (a) and (b), $U$ contains a node of $Z$ after $A$ and before the next node $W_1$ of $W$. Let $Z_1$ be the first such node. Let $\mathcal{H}$ consist of $U$ alone, so that $W_0$ has no other edge. Let $E(A\mid z_1)=\sigma z_1$ and $E(A\mid w_1)=\gamma w_1$, where $\sigma$ and $\gamma$ are powers of $\rho$. By \eqref{eq:identity} with $\alpha=\rho\gamma w_1$, $\beta=\rho a$ and $\delta=\rho\sigma z_1$, summing over $w_0$ gives a function of $a$ times a function of $w_1$ times
\[
1+\frac{\rho^2(\gamma w_1-\sigma z_1)(a-\sigma z_1)}{1-\rho^2\sigma^2},
\]
which has a nonzero determinant. There is no directed path from $A$ to $Y$ in $\mathcal{H}$. So the matrix argument applies to $A$ and to the tie of $W_1$.

Suppose finally that $A\in Y$. In (a) and (b) of Lemma~\ref{lem:standard}, there would be a walk from $A$ through $W_0$ to $Z$ on which all inner nodes are colliders in $W$, which contradicts Condition~1. So (c) holds. Let $\mathcal{H}$ consist of the chain from $Z_0$ to $X_1$, the walk $L$, and the edge between $W_0$ and $A$, and write $Y_0$ for $A$. The inner nodes of $L$ and $W_0$ form a cluster with the causes $X_1$ and $Y_0$. Choose the sum $x_1(1+y_0)m/2$. Then $p(m\mid c)=1/2$, where $c$ refers to the clusters of the chain, and $p(m\mid z_0,c)=(1+\delta m)/2$ with $\delta=\eta z_0\Theta/2$. By \eqref{eq:identity} with $\alpha=0$ and $\beta=\eta x_1(1+y_0)/2$,
\[
q_z(x,y_0)=\frac12\sum_cp(c)\,p(x\mid z_0,c)\Bigl\{1-\frac{\delta(\beta-\delta)}{1-\delta^2}\Bigr\},
\]
so
\[
q_z(x,1)-q_z(x,-1)=-\frac{\eta^2z_0x_1P_1(x)}{4(1-\delta^2)}\neq0 .
\]
But no directed path leads from $X$ to $Y_0$ in $\mathcal{H}$, so $p\{y_0\mid\doo(x)\}=1/2$.
\end{proof}

\subsection{The walk and the tie do not meet in a collider}

\begin{lemma}\label{lem:noncollider}
The napkin formula is not valid in $\mathcal{G}$ if $W_0$ is not a collider where $L$ and $U$ meet.
\end{lemma}

\begin{proof}
Let $C$ be the set of inner nodes of $L$. Suppose first that (a) of Lemma~\ref{lem:standard} holds. Let $\mathcal{H}$ consist of $L$ and $U$. The nodes in $C$ form a cluster with the causes $X_1$ and $W_0$. Choose the sum $(x_1+w_0)m$, and fix the values of the nodes of $C$ in $Z$ at $1$. If $C$ contains nodes in $W$, their distribution given $w_0$ is uniform, and \eqref{eq:identity} with $\alpha=0$, $\beta=\eta(x_1+w_0)$ and $\delta=\eta w_0$ gives the factor $1-\eta^2w_0x_1/(1-\eta^2)$. If $C\subseteq Z$, then $m=1$, and the factor is
\[
\frac{1+\eta(x_1+w_0)}{1+\eta w_0}=1+\frac{\eta x_1(1-\eta w_0)}{1-\eta^2}.
\]
Both have nonzero determinants, so the matrix argument applies.

Suppose next that (b) holds and $C$ is not empty. Then an inner node of $L$ is linked to $Z$ by a walk with inner nodes in $W$. Indeed, if this is not given directly, then the last edge of $L$ is into $W_0$, and $W_0$ is linked in this way. Extend this walk by the last edge of $L$, which is bidirected. It then leads into the last node of $C$, with $W_0$ as a collider in $W$. Let $\mathcal{H}$ consist of $L$, $U$ and the linking walk, which starts at $Z_0$. The nodes in $C$ and the inner nodes of the linking walk form a cluster with the causes $X_1$, $W_0$ and $Z_0$. Choose the sum $(x_1+w_0z_0)m$. By \eqref{eq:identity} with $\alpha=0$, $\beta=\eta(x_1+w_0z_0)$ and $\delta=\eta w_0z_0$, the cluster gives the factor $1-\eta^2x_1w_0z_0/(1-\eta^2)$, which has a nonzero determinant. So the matrix argument applies.

Suppose that (b) holds and $C$ is empty. Then $L$ is a single edge into $W_0$. As $W_0$ is not a collider, $U$ starts with an edge out of $W_0$. By Condition~3, the edge $L$ is not bidirected, so it is $X_1\to W_0$. As $U$ has no colliders, it is a directed path. If it contains a node of $X$, Lemma~\ref{lem:case0} applies. Otherwise, let $\mathcal{H}$ consist of $L$, $U$ and the walk that links $W_0$ to $Z$, which starts at $Z_0$. Here $W_0$ and the inner nodes of the linking walk form a cluster with the causes $X_1$ and $Z_0$. Choose the sum $w_0x_1+mz_0$, where $m$ is the product over the whole cluster. Then $p\{w_0\mid\doo(x_1)\}=(1+\eta w_0x_1)/2$, and all values of the cluster are equally likely in $p(w)$. If the linking walk has inner nodes, summing over them gives
\[
Q(x_1,w_0)=\frac14E\Bigl(1+\frac{\eta w_0x_1}{1+\eta mz_0}\Bigr)=\frac14\Bigl(1+\frac{\eta w_0x_1}{1-\eta^2}\Bigr),
\]
where $m$ is uniformly distributed. If it has none, then $m=w_0$ and
\[
Q(x_1,w_0)=\frac14\Bigl(1+\frac{\eta w_0x_1}{1+\eta w_0z_0}\Bigr)=\frac14\Bigl(1-\frac{\eta^2x_1z_0}{1-\eta^2}+\frac{\eta w_0x_1}{1-\eta^2}\Bigr).
\]
As in the proof of Lemma~\ref{lem:case0}, the formula can be correct only if $Q(x_1,w_0)$ is proportional to $1+\eta w_0x_1$ as a function of $w_0$. This is not the case, where we take $x_1=z_0$ in the second formula.

Suppose that (c) holds and $C$ is empty. Then $L$ is a single edge into $W_0$. As before, it is $X_1\to W_0$, and $U$ is a directed path from $W_0$ to $Y$. If $U$ contains a node of $X$, Lemma~\ref{lem:case0} applies to a part of $U$. Otherwise, it applies to the chain from $Z_0$ to $X_1$ and the directed path that consists of $L$ and $U$.

Suppose finally that (c) holds and $C$ is not empty. Let $\mathcal{H}$ consist of the chain from $Z_0$ to $X_1$, the walk $L$, and $U$. The nodes in $C$ form a cluster with the causes $X_1$ and $W_0$. Let $s=(1+w_0)/2$, which is $1$ or $0$, and choose the sum $sx_1m$. The chain is modelled as before, with one change. If a cluster lies between $N_{r-1}$ and $N_r=X_1$, its sum is $(n_{r-1}+x_1)m_r$ instead of $n_{r-1}x_1m_r$, and $\eta$ is replaced by a separate small number $\zeta$ for this cluster. The variable $c$ is still uniformly distributed. Let $e_0=E(X_1\mid c)$ and $e_1=E(X_1\mid z_0,c)$. By \eqref{eq:identity} with $\alpha=\eta se_0$, $\beta=\eta sx_1$ and $\delta=\eta se_1$, summing over $m$ and $c$ gives the function
\[
Q(x,w_0)=\frac12\sum_cp(c)\,p(x\mid z_0,c)\Bigl\{1+\frac{\eta^2s(e_0-e_1)(x_1-e_1)}{1-\eta^2s^2e_1^2}\Bigr\}.
\]
We show that $Q(x,1)$ and $Q(x,-1)$ are not proportional as functions of $x$. Then there are two values of $x$ for which the corresponding $2\times2$ matrix has a nonzero determinant. As no directed path leads from the chain to $Y$ in $\mathcal{H}$, the matrix argument applies.

By definition of $e_1$, the sum over $x$ of $p(x\mid z_0,c)(x_1-e_1)$ is zero. So $Q(x,1)$ and $Q(x,-1)$ have the same positive sum over $x$. If they were proportional, they would be equal, and
\[
r(x)=\sum_cp(c)\,p(x\mid z_0,c)\,\frac{(e_0-e_1)(x_1-e_1)}{1-\eta^2e_1^2}
\]
would be zero for all $x$. We show that this is not so.

If $N_{r-1}$ and $X_1$ are joined by an edge, \eqref{eq:chain} gives $e_0=0$ and $e_1=z_0\Theta$. So $r(x)$ is a positive constant times $\Theta^2P_0(x)-z_0x_1P_1(x)$. By \eqref{eq:chain} and \eqref{eq:PQ}, $P_1(x)/P_0(x)$ is the product of $\rho$ for each edge and $\eta^2n_{i-1}n_i$ for each cluster in the chain. It is not zero and does not depend on $x_1$, because the last factor belongs to an edge. As $\Theta^2P_0(x)>0$ and $z_0x_1P_1(x)/P_0(x)$ changes its sign with $x_1$, $r(x)$ is nonzero for at least one of the two values of $x_1$.

If a cluster lies between $N_{r-1}$ and $X_1$, let $c'$ denote the values of the other clusters, and let $\Theta'=\theta_1\cdots\theta_{r-1}$, with $\Theta'=1$ if $r=1$. Then $e_0=\zeta m_r$ and $e_1=\zeta m_r/(1+\zeta m_rz_0\Theta')$, so $e_0-e_1=\zeta^2z_0\Theta'+O(\zeta^3)$. Hence
\[
r(x)=\frac12\zeta^2z_0x_1\sum_{c'}p(c')\,p(n_1,\ldots,n_{r-1}\mid z_0,c')\,\Theta'+O(\zeta^3).
\]
The sum is the function $P_1$ of the shorter chain from $Z_0$ to $N_{r-1}$, which is not zero, or $1$ if $r=1$. So $r(x)\neq0$ for small $\zeta$.
\end{proof}

\subsection{Conclusion}

If one of Conditions 1--4 fails, then one of Lemmas~\ref{lem:v1}, \ref{lem:v2}, \ref{lem:collider} and~\ref{lem:noncollider} shows that the formula is not valid in $\mathcal{G}$. So Conditions 1--4 are necessary. If they hold, then $\mathcal{A}_{\underline{X}}$ has the properties (a) and (b) in Theorem~1 by Section~\ref{sec:implied}, and the formula is valid by Lemma~\ref{lem:sufficient}. This proves Theorem~2.

Theorem~1 follows as well. The properties (a) and (b) are sufficient by Lemma~\ref{lem:sufficient}. If the formula is valid, then Conditions 1--4 hold, as we have just shown, and so $\mathcal{A}_{\underline{X}}$ has both properties by Section~\ref{sec:implied}.

\section{Proof of Proposition 1}

The graph contains $W_1\to Y$, $X\to W_2$, $W_1\leftrightarrow W_2$ and $X\leftrightarrow Z$. As no directed path leads from $X$ to $Y$, $p\{y\mid\doo(x)\}=p(y)$. The graph gives $Y\indep\{X,Z,W_2\}\mid W_1$ and $W_1\indep\{X,Z\}$. So
\begin{equation}\label{eq:exq}
q_z(x,y)=\sum_{w_1}p(y\mid w_1)\sum_{w_2}p(x\mid z,w_1,w_2)\,p(w_1,w_2).
\end{equation}

Consider a linear Gaussian model. We give the computation for real variables. For vectors it is the same, with matrices as coefficients. Let $E(X\mid z,w)=\alpha_0+\alpha z+\beta_1w_1+\beta_2w_2$. As $W_1$ is uncorrelated with $X$ and with $Z$,
\[
0=\mathrm{cov}(W_1,X)=\alpha\,\mathrm{cov}(W_1,Z)+\mathrm{cov}(W_1,\beta_1W_1+\beta_2W_2)=\mathrm{cov}(W_1,\beta_1W_1+\beta_2W_2).
\]
Now draw $W$ from $p(w)$, then $X$ from $p(x\mid z,w)$, and then $Y$ from $p(y\mid w_1)$. The covariance of $W_1$ and $X$ under this distribution is $\mathrm{cov}(W_1,\beta_1W_1+\beta_2W_2)=0$. The variables are jointly normal, so $W_1$ and $X$ are independent under this distribution. Hence $Y$ and $X$ are independent as well, and the formula equals $p(y)$.

To see that the formula is not valid, consider the model in Section~6 of the paper. All variables take the values $0$ and $1$, and $X$ and $W_1$ are independent and uniformly distributed. Let $1/2<r<1$. We have $Z=X$ with probability $r$ and $Y=W_1$ with probability $r$, independently of the other variables. If $W_1=1$, then $W_2=X$ with probability $r$. If $W_1=0$, then $W_2$ is uniformly distributed. The unobserved common causes are exact copies of $X$ and of $W_1$. All probabilities of the observed variables are positive, and $\mathrm{pr}(Y=1)=1/2$. Take $z=1$ and $x=0$. If $w_1=0$, then $p(x\mid z,w)=1-r$ for both values of $w_2$. If $w_1=1$, it is $(1-r)^2/\{(1-r)^2+r^2\}$ for $w_2=1$ and $1/2$ for $w_2=0$, and $p(w_2\mid w_1)=1/2$ for both values. The inner sum in \eqref{eq:exq} is therefore $a_0/2$ for $w_1=0$ and $a_1/2$ for $w_1=1$, where
\[
a_0=1-r,\qquad a_1=\frac14+\frac{(1-r)^2}{2\{(1-r)^2+r^2\}} .
\]
For $y=1$, this gives
\[
\phi(y\mid x;z)=\frac{(1-r)a_0+ra_1}{a_0+a_1} .
\]
As $r\to1$, we have $a_0\to0$ and $a_1\to1/4$, so this value tends to $1$. For $r=19/20$, we have $a_0=1/20$ and $a_1=91/362$, and the value is $17471/21820\approx0.80$. For $x=1$, the numbers $a_0$ and $a_1$ are replaced by $1-a_0$ and $1-a_1$, and the value is $54929/122980\approx0.45$. Both differ from $1/2$, so the formula is not valid.

\section{Proof of Corollary 1}

\subsection{Graphs with the edge $X\to Y$}

Suppose that the formula is valid. By Theorem~2, $\mathcal{P}$ satisfies Conditions 1--4. By Condition~1, no edge joins $Z$ and $Y$. By Condition~3, $X\to Y$ is the only edge between $X$ and $Y$. We show that $p\{y\mid\doo(x)\}$ equals one of the two expressions in the corollary, $p(y\mid x)$ or $\sum_wp(y\mid x,w)\,p(w)$, or that $\mathcal{P}$ is the napkin graph.

If no edge joins $W$ and $Y$, then $X\to Y$ is the only edge at $Y$, so $Y\indep\{W,Z\}\mid X$. Hence $p(x,y\mid z,w)=p(y\mid x)\,p(x\mid z,w)$, and the formula equals $p(y\mid x)$.

From now on, an edge joins $W$ and $Y$, so $W$ is tied to $Y$. By Condition~3, $\mathcal{P}$ does not contain $W\to X$. By Condition~4, no collider walk from $X$ to $W$ has $Z$ as an inner node, so $\mathcal{P}$ does not contain both an edge between $X$ and $Z$ that is into $Z$ and an edge between $W$ and $Z$ that is into $Z$.

Suppose that $\mathcal{P}$ contains $W\to Y$ and $X\to W$. By Condition~4, $W$ is not linked to $Z$. So no edge between $Z$ and $W$ is into $W$, and no edge joins $X$ and $Z$, because this edge and $X\to W$ would link $W$ to $Z$. Hence $W\to Z$ is the only possible edge at $Z$, and $Z\indep\{X,Y\}\mid W$. So $q_z(x,y)=p(x,y)$, and the formula equals $p(y\mid x)$.

Suppose that $\mathcal{P}$ contains $W\to Y$ but not $X\to W$. By Condition~3, $\mathcal{P}$ does not contain $W\leftrightarrow X$, so no edge joins $W$ and $X$. The node $Y$ has no children, because $Y\to W$ would create a cycle. For the next two m-separations we use the definition by paths. We call a path open given $S$ if every collider on it is in $S$ or has a descendant in $S$ and no other inner node is in $S$. A path between $X$ and $W$ that contains $Y$ as an inner node is not open given $Z$, because $Y$ is a collider without descendants. Any other path goes from $X$ through $Z$ to $W$. It is not open given $Z$, because $Z$ is not a collider on it. So $X\indep W\mid Z$ and $q_z(x,y)=p(x\mid z)\sum_wp(y\mid x,z,w)\,p(w)$. Moreover, $Y\indep Z\mid\{X,W\}$. Indeed, if a path from $Z$ to $Y$ ends with $X\to Y$ or $W\to Y$, it is not open given $\{X,W\}$, because $X$ or $W$ is not a collider on it. If it ends with $W\leftrightarrow Y$, it consists of an edge between $Z$ and $W$ and this edge, because no edge joins $X$ and $W$. By Condition~1, the edge between $Z$ and $W$ is not into $W$, so $W$ is not a collider and the path is not open given $W$. So the formula equals $\sum_wp(y\mid x,w)\,p(w)$.

It remains to consider the case that every edge between $W$ and $Y$ is into $W$. By Condition~1, no edge between $Z$ and $W$ is into $W$. By Condition~4 with the edge between $Y$ and $W$ as the collider walk, $W$ is not linked to $Z$. If no edge joins $X$ and $Z$, then $W\to Z$ is the only possible edge at $Z$, so $Z\indep\{X,Y\}\mid W$, and the formula equals $p(y\mid x)$ as before. Otherwise, an edge joins $X$ and $Z$. Then $\mathcal{P}$ contains neither $X\to W$ nor $Y\to W$, since this edge, continued by $X\to W$ or by $X\to Y\to W$, would link $W$ to $Z$. So $\mathcal{P}$ contains $W\leftrightarrow Y$, and $W\leftrightarrow X$ is the only possible edge between $W$ and $X$.

If $\mathcal{P}$ does not contain $W\to Z$, then $W$ has no children, and no edge joins $W$ and $Z$. A path from $W$ to $Z$ without colliders would start with $W\leftrightarrow X$ or $W\leftrightarrow Y$. As $Y$ has no children, it would start with $W\leftrightarrow X$ and continue with $X\to Z$. Then $Z\leftarrow X\leftrightarrow W$ would link $W$ to $Z$, a contradiction. So $W\indep Z$. Hence $q_z(x,y)=p(x,y\mid z)$, and the formula equals $p(y\mid x,z)$. As the formula is valid, it does not depend on $z$, so it equals $p(y\mid x)$.

If $\mathcal{P}$ contains $W\to Z$, then no edge between $X$ and $Z$ is into $Z$, so the edge between $X$ and $Z$ is $Z\to X$. Hence $\mathcal{P}$ consists of $W\to Z\to X\to Y$, $W\leftrightarrow Y$ and possibly $W\leftrightarrow X$. If $\mathcal{P}$ does not contain $W\leftrightarrow X$, then $W$ is not a descendant of $X$, and $X\indep Y\mid W$ in $\mathcal{P}_{\underline{X}}$, because $W$ is not a collider on the walk $X\leftarrow Z\leftarrow W\leftrightarrow Y$. By the criterion of \citet{pearl1995} for adjustment, $p\{y\mid\doo(x)\}=\sum_wp(y\mid x,w)\,p(w)$. If $\mathcal{P}$ contains $W\leftrightarrow X$, it is the napkin graph.

In all cases in which the formula equals one of the two expressions, so does $p\{y\mid\doo(x)\}$, because the formula is valid. These equalities use only m-separations in $\mathcal{P}$, so they hold in every causal model of $\mathcal{G}$. Finally, let $\mathcal{P}$ be the napkin graph. If $S$ is the empty set, the walk $X\leftarrow Z\leftarrow W\leftrightarrow Y$ has no collider. If $S$ is a nonempty subset of $\{W,Z\}$, consider the path $X\leftrightarrow W\leftrightarrow Y$. Its only inner node $W$ is a collider, and it is in $S$ or has the descendant $Z$ in $S$. So $X$ and $Y$ are not m-separated given $S$, neither in $\mathcal{P}_{\underline{X}}$ nor in $\mathcal{G}_{\underline{X}}$. The necessary and sufficient criterion for adjustment \citep{shpitser2010,perkovic2018} excludes this, so adjustment for $S$ is not valid.

\subsection{Graphs without the edge $X\to Y$}

Suppose now that $\mathcal{P}$ does not contain $X\to Y$ and that the formula is valid. By Conditions~1 and~3, no edge joins $Y$ to $X$ or to $Z$. So $W$ is the only node to which $Y$ can be joined. We follow the same cases.

If no edge joins $W$ and $Y$, then $Y$ is independent of the other variables, and the formula equals $p(y\mid x)$. If $\mathcal{P}$ contains $W\to Y$, the arguments above apply without change, and the formula equals $p(y\mid x)$ or $\sum_wp(y\mid x,w)\,p(w)$.

It remains to consider the case that every edge between $W$ and $Y$ is into $W$. As before, $\mathcal{P}$ contains neither $W\to X$ nor an edge between $Z$ and $W$ that is into $W$, and $W$ is not linked to $Z$. If no edge joins $X$ and $Z$, the formula equals $p(y\mid x)$. Otherwise, $\mathcal{P}$ does not contain $X\to W$, because this edge would link $W$ to $Z$. If $\mathcal{P}$ does not contain $W\to Z$, then $W\indep Z$ as before, because a path without colliders from $W$ to $Z$ cannot pass through $Y$, and the formula equals $p(y\mid x)$. If $\mathcal{P}$ contains $W\to Z$, then the edge between $X$ and $Z$ is $Z\to X$. If $\mathcal{P}$ does not contain $W\leftrightarrow X$, then adjustment for $W$ is valid as before. Otherwise, $\mathcal{P}$ consists of $W\to Z\to X$, $W\leftrightarrow X$, and $W\leftrightarrow Y$ or $Y\to W$ or both. These are the three further graphs mentioned in Section~5 of the paper. They satisfy Conditions 1--4. In particular, $W$ is not linked to $Z$, because $X$ is a collider on the walk $Z\to X\leftrightarrow W$. The only edges at $Y$ lead to $W$, so $X$ has no effect on~$Y$. Adjustment is not valid for any subset of $\{W,Z\}$, for the same reasons as in the napkin graph.

\section{Proof of Corollary 2}

\subsection{The conditions are sufficient}

Let $\mathcal{P}_C=\mathcal{G}(R\cup C)$. No directed edge of $\mathcal{P}_C$ leads from $R$ to $C$, because $C$ contains no descendant of a node in $R$. Take a causal model of $\mathcal{G}$. As in Section~\ref{sec:suff}, write every node in $R\cup C$ as a function of its parents in $\mathcal{P}_C$ and of independent noise terms, where two nodes share a noise term if and only if they are joined by a bidirected edge in $\mathcal{P}_C$. Divide $C$ into districts, so that two nodes of $C$ are in the same district if a path of bidirected edges in $C$ joins them. The values of the nodes in $C$ depend only on the noise terms that enter their equations, and nodes in different districts share no noise term. So, given $C=c$, the collections of noise terms that belong to different districts of $C$ are independent of each other and of all other noise terms.

Fix $c$. Regard the noise terms that belong to one district as a single unobserved variable, with its distribution given $c$, and replace the nodes of $C$ in the equations of $R$ by their values. This gives a model for $R$ given $C=c$. Two nodes in $R$ depend on the same unobserved variable or noise term if and only if $\mathcal{P}_C$ contains a path of bidirected edges between them with all inner nodes in $C$, that is, if and only if they are joined by a bidirected edge in $\mathcal{Q}$. The directed edges of $\mathcal{Q}$ are those of $\mathcal{P}_C$ between nodes in $R$. The density of $R$ given $c$ is positive. So this is a causal model of $\mathcal{Q}$. If $\mathcal{Q}$ satisfies Conditions 1--4, Theorem~2 shows that the ratio in equation~(2) of the paper is the density of $Y$ in this model after $X$ is set to~$x$. As no node of $C$ is a descendant of a node in $X$, setting $X$ to $x$ does not change the distribution of $C$ and of the noise terms. So this density is $p\{y\mid\doo(x),c\}$, and
\[
p\{y\mid\doo(x)\}=\sum_cp(c)\,p\{y\mid\doo(x),c\}
\]
gives equation~(2).

\subsection{The conditions are necessary}

Suppose that $\mathcal{Q}$ violates one of Conditions 1--4. Let $\mathcal{Q}_0$ be the graph obtained from $\mathcal{P}_C$ by deleting $C$. It has the same directed edges as $\mathcal{Q}$, and its bidirected edges are also in $\mathcal{Q}$. Among the sets $S$ of bidirected edges of $\mathcal{Q}$ that are not in $\mathcal{Q}_0$, choose a smallest one such that the graph obtained by adding $S$ to $\mathcal{Q}_0$ violates one of the conditions. We denote this graph by $\mathcal{Q}_S$. By Sections~\ref{sec:tools}--\ref{sec:last}, there is a causal model of $\mathcal{Q}_S$ in which the formula fails, all variables have finitely many values, each bidirected edge $e$ corresponds to one unobserved common parent, and all probabilities are positive, also those of $R$ given the unobserved variables. Let $\nu_e$ be the distribution of the unobserved common parent for $e$.

We construct a model for $\mathcal{P}_C$. For each edge $e\in S$, which joins two nodes $A$ and $B$, choose a path $A\leftrightarrow C_1\leftrightarrow\cdots\leftrightarrow C_k\leftrightarrow B$ in $\mathcal{P}_C$ with $C_1,\ldots,C_k\in C$. Let the unobserved common parents for the edges of this path have independent components $U_0,\ldots,U_k$, each with probabilities proportional to $\nu_e^{1/(k+1)}$. In the equation of $A$, the unobserved common parent for $e$ is replaced by $U_0$, and in the equation of $B$ by $U_k$. The node $C_i$ has a component for $e$ that records whether $U_{i-1}=U_i$ and, if this is not the case, also the values of $U_{i-1}$ and $U_i$. All other edges between $C$ and $R$ or within $C$ have no influence, and nodes of $C$ without such a component are independent and uniformly distributed on two values. The nodes in $R$ are otherwise generated as in the model of $\mathcal{Q}_S$.

Fix a value $c$ of $C$ that has positive probability, and consider an edge $e\in S$. If all components for $e$ record equality, then $U_0=\cdots=U_k$, and this common value has the distribution $\nu_e$ given $c$. If one of them records two different values, then these values and the other components determine $U_0$ and $U_k$, so $U_0$ and $U_k$ are constant given $c$. The components for different edges are independent. So, given $c$, the nodes in $R$ follow a model of the graph obtained by adding to $\mathcal{Q}_0$ only the edges in $S$ whose components all record equality. If these are all edges in $S$, this is the model of $\mathcal{Q}_S$ from above, in which the formula fails. Otherwise, the graph satisfies Conditions 1--4 by the choice of $S$, so the formula is correct given~$c$.

Let $\pi$ be the probability that the components for all edges in $S$ record equality. Then $\pi>0$, and the difference of the two sides of equation~(2) is $\pi$ times the difference of $p\{y\mid\doo(x)\}$ and $\phi(y\mid x;z)$ in the model of $\mathcal{Q}_S$. So equation~(2) fails for some $x$, $y$ and $z$.

In this model, some values of $C$ can have probability zero. Replace each node of $C$, with a small probability $\varepsilon$, by a uniformly distributed value. Then all probabilities are positive. As $\varepsilon\to0$, the terms on the right of equation~(2) that belong to values $c$ with probability zero in the original model tend to zero, because the ratio is at most $1$, and the other terms converge to those of the original model. So equation~(2) still fails if $\varepsilon$ is small. Finally, the second part of the proof of Lemma~\ref{lem:unfold}, with $R\cup C$ in place of $R$ and $\mathcal{P}_C$ in place of $\mathcal{P}$, turns this model into a causal model of $\mathcal{G}$ in which equation~(2) fails.

\section{Details of the examples}

\subsection{Example 2}

We use the graph in Fig.~2(a) of the paper, which has the edges $W_1\to Z_1\to X\to Y$, $W_1\leftrightarrow X$, $W_1\leftrightarrow Y$, $X\leftarrow Z_2$ and $Z_2\to W_2\to Y$.

A subset $S$ of $\{W_1,W_2,Z_1,Z_2\}$ is valid for adjustment only if $X\indep Y\mid S$ in $\mathcal{G}_{\underline{X}}$ \citep{shpitser2010,perkovic2018}. If $S$ contains $W_1$ or $Z_1$, the path $X\leftrightarrow W_1\leftrightarrow Y$ violates this, because its only inner node $W_1$ is a collider and is in $S$ or has the descendant $Z_1$ in $S$. If $S$ contains neither, the path $X\leftarrow Z_1\leftarrow W_1\leftrightarrow Y$ violates it.

Now consider the surrogate criterion for disjoint sets $W$ and $Z$ among the four variables. By (b), $X\indep Y\mid Z$ in $\mathcal{G}_{\overline{Z}\underline{X}}$. The path $X\leftarrow Z_2\to W_2\to Y$ violates this unless $Z$ contains $Z_2$ or $W_2$. By (c), $Y\indep Z\mid X$ in $\mathcal{G}_{\overline{Z\cup X}}$. If $W_2\in Z$, the edge $W_2\to Y$ violates this. If $Z_2\in Z$ and $W_2\notin Z$, the path $Z_2\to W_2\to Y$ violates it. So the criterion fails.

Let $W=\{W_1,W_2\}$ and $Z=\{Z_1,Z_2\}$. Let $U_1$ be the noise terms that $W_1$ shares with $X$, and $U_2$ those that it shares with $Y$. We have $W_1\indep W_2$, and given $w_1$, the pair $(U_1,U_2)$ is independent of $(Z_1,Z_2,W_2)$. So
\begin{align*}
\sum_wp(x,y\mid z,w)\,p(w)&=\sum_{w_2}p(w_2)\sum_{u_1,u_2}\sum_{w_1}p(w_1,u_1,u_2)\,p(x\mid z,u_1)\,p(y\mid x,w_2,u_2)\\
&=\sum_{u_1}p(u_1)\,p(x\mid z,u_1)\sum_{w_2}p(w_2)\sum_{u_2}p(u_2)\,p(y\mid x,w_2,u_2),
\end{align*}
since $U_1$ and $U_2$ are independent. The first factor is $p\{x\mid\doo(z)\}$. The sum over $u_2$ is $p\{y\mid\doo(x),\doo(w_2)\}$, and as $W_2$ shares no unobserved cause with $Y$ and is not affected by $X$, the sum over $w_2$ is $p\{y\mid\doo(x)\}$.

It remains to show that no other choice of disjoint sets $W$ and $Z$ among the four variables, which may be empty, satisfies Conditions 1--4. Recall that the conditions refer to $\mathcal{P}$, the latent projection onto the variables that are used. We first consider $W_1$ and $Z_1$. If $W_1\in Z$, then $W_1\leftrightarrow Y$ violates Condition~1. Suppose that $W_1$ is not used. If $Z_1\in Z$, then $\mathcal{P}$ contains $Z_1\leftrightarrow Y$, which violates Condition~1. If $Z_1\in W$, then $Z_1$ is tied to $Y$ by this edge, and $Z_1\to X$ violates Condition~3. If $Z_1$ is not used either, then $\mathcal{P}$ contains $X\leftrightarrow Y$, which violates Condition~3. So $W_1\in W$, and $W_1$ is tied to $Y$. If $Z_1$ is not used, then $\mathcal{P}$ contains $W_1\to X$, which violates Condition~3. If $Z_1\in W$, then $Z_1\leftarrow W_1\leftrightarrow Y$ is a tie of $Z_1$, and $Z_1\to X$ violates Condition~3. So $Z_1\in Z$.

Next, consider $W_2$ and $Z_2$. If $W_2\in Z$, then $W_2\to Y$ violates Condition~1. If $W_2$ is not used, then $\mathcal{P}$ contains $Z_2\to Y$, which violates Condition~1 if $Z_2\in Z$ and Condition~3 together with $Z_2\to X$ if $Z_2\in W$. If neither is used, then $\mathcal{P}$ contains $X\leftrightarrow Y$, which violates Condition~3. So $W_2\in W$. If $Z_2$ is not used, then $\mathcal{P}$ contains $W_2\leftrightarrow X$, and the tie $W_2\to Y$ starts with an edge out of $W_2$, which violates Condition~3. If $Z_2\in W$, then $Z_2\to W_2\to Y$ is a tie of $Z_2$, and $Z_2\to X$ violates Condition~3. So $Z_2\in Z$, and only the choice above remains.

\subsection{Further graphs}

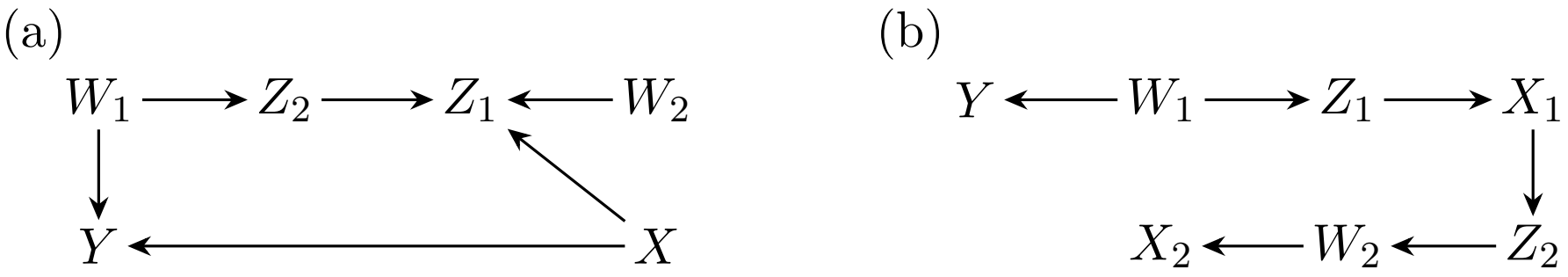
\begin{figure}[t]
\centering
\begin{tikzpicture}[causal, x=1.4cm, y=1.1cm]
\begin{scope}
\node at (-0.35,1.45) {(a)};
\node (W1) at (0,1) {$W_1$}; \node (Z2) at (1,1) {$Z_2$}; \node (Z1) at (2,1) {$Z_1$}; \node (W2) at (3,1) {$W_2$};
\node (Y) at (0,0) {$Y$}; \node (X) at (3,0) {$X$};
\draw[dir] (W1)--(Y); \draw[dir] (W1)--(Z2); \draw[dir] (Z2)--(Z1); \draw[dir] (W2)--(Z1); \draw[dir] (X)--(Z1); \draw[dir] (X)--(Y);
\end{scope}
\begin{scope}[xshift=6.6cm]
\node at (-0.35,1.45) {(b)};
\node (Y) at (0,1) {$Y$}; \node (W1) at (1,1) {$W_1$}; \node (Z1) at (2,1) {$Z_1$}; \node (X1) at (3,1) {$X_1$};
\node (X2) at (1,0) {$X_2$}; \node (W2) at (2,0) {$W_2$}; \node (Z2) at (3,0) {$Z_2$};
\draw[dir] (W1)--(Y); \draw[dir] (W1)--(Z1); \draw[dir] (Z1)--(X1); \draw[dir] (X1)--(Z2); \draw[dir] (Z2)--(W2); \draw[dir] (W2)--(X2);
\end{scope}
\end{tikzpicture}
\caption{Two graphs with several nodes in $W$ and $Z$. The formula is valid in (a) but not in (b).}
\label{fig:more}
\end{figure}

The following examples illustrate ties and collider walks in graphs with several nodes in $W$ and $Z$.

\begin{example}
In Fig.~\ref{fig:more}(a), $W_1$ is tied to $Y$ and $W_2$ is not. The only collider walk that starts in $X\cup Y$ and ends in $W_1$ is the edge $Y\leftarrow W_1$, so Condition~4 holds, and the other conditions hold as well. The formula is valid because the sum over $w$ splits into two factors. Since $W_1$ and $W_2$ are independent, $Y$ depends only on $X$ and $W_1$, and $X$ depends only on $W_2$ once $z$ is fixed, we have
\[
\sum_w p(x,y\mid z,w)\,p(w)=\Bigl\{\sum_{w_1}p(y\mid x,w_1)\,p(w_1)\Bigr\}\Bigl\{\sum_{w_2}p(x\mid z,w_2)\,p(w_2)\Bigr\}.
\]
The second factor cancels from the ratio, and the first one is $p\{y\mid\doo(x)\}$. The graph in Fig.~\ref{fig:aux}(a) extends this one by a second node in $X$.
\end{example}

\begin{example}
In Fig.~\ref{fig:more}(b), the walk $W_2\leftarrow Z_2\leftarrow X_1\leftarrow Z_1\leftarrow W_1\to Y$ has no collider. Between $W_2$ and $W_1$ it contains $X_1$, but also $Z_1$. So $W_2$ is tied to $Y$, and $W_2\to X_2$ violates Condition~3.
\end{example}

\begin{example}
This example shows that valid choices of $W$ cannot always be combined, as stated in the discussion of the paper. Add a node $W_3$ with the edges $W_1\leftrightarrow W_3\leftrightarrow W_2$ to the graph in Fig.~1(b) of the paper, which consists of the napkin graph on $W_1$, $Z$, $X$ and $Y$ and the edge $Z\to W_2$. For $W=\{W_1,W_2\}$, the latent projection removes $W_3$ without adding an edge, because $W_3$ is a collider between $W_1$ and $W_2$. So $\mathcal{P}$ is the graph in Fig.~1(b), and the formula is valid. For $W=\{W_1,W_3\}$, the node $W_2$ is removed without adding an edge, so $\mathcal{P}$ is the napkin graph with the additional edge $W_1\leftrightarrow W_3$. Neither $W_1$ nor $W_3$ is linked to $Z$, and Conditions 1--4 hold.

Suppose now that $W$ contains $W_1$, $W_2$ and $W_3$. If $Z$ is used in its own set, then the walk $Y\leftrightarrow W_1\leftrightarrow W_3\leftrightarrow W_2\leftarrow Z$ violates Condition~1. If the node $Z$ belongs to $W$ instead, it is tied to $Y$ by $Z\leftarrow W_1\leftrightarrow Y$, and $Z\to X$ violates Condition~3. If it is not used, then $\mathcal{P}$ contains $W_1\to X$, which violates Condition~3 because $W_1$ is tied to $Y$. So no valid choice of $W$ contains all three nodes.
\end{example}

\section{Checking the conditions}

\subsection{Walks in the original graph}

The conditions refer to walks in $\mathcal{P}$, but they can be checked in $\mathcal{G}$ without computing the latent projection.

\begin{lemma}\label{lem:original}
Every walk in $\mathcal{P}$ arises from a walk in $\mathcal{G}$ on which no node outside $R$ is a collider, if each part between two consecutive nodes in $R$ is replaced by a single edge. Conversely, if on a walk in $\mathcal{G}$ no node outside $R$ is a collider, then each part between two consecutive nodes $A$ and $B$ in $R$ with $A\neq B$ can be replaced by an edge of $\mathcal{P}$. This edge is into $A$ or into $B$ if and only if the part is into $A$ or into $B$, respectively.
\end{lemma}

\begin{proof}
The first claim holds by the definition of the latent projection. For the second one, consider such a part. Its inner nodes are outside $R$ and are not colliders. So it is a directed path, or it consists of two directed paths, to $A$ and to $B$, that start at the same node or at two nodes joined by a bidirected edge. In the first case, $\mathcal{P}$ contains the corresponding directed edge. In the second case, if the two directed paths have nodes in common, let both start at the last common node on the path to $A$ instead. This gives a path without colliders that is into $A$ and into $B$ and whose inner nodes are outside $R$, so $\mathcal{P}$ contains $A\leftrightarrow B$.
\end{proof}

A walk in $\mathcal{G}$ can also have a part that leads from a node $A$ in $R$ back to $A$. As $\mathcal{G}$ has no directed cycle, such a part is into $A$ at both ends. If $A$ is required to be a collider at both visits, or not to be a collider at both visits, the same holds if the part is left out. So a search that also follows such parts gives the same result.

\subsection{The searches}

All searches below extend walks edge by edge in $\mathcal{G}$. They continue through nodes outside $R$ only if these are not colliders, and such nodes do not change what is recorded about the walk. A search stores pairs of a node and a state, where the state takes a bounded number of values, and it extends each pair at most once. So the number of steps is at most proportional to the number of nodes and edges of $\mathcal{G}$. If each pair is stored together with the pair from which it was reached, the search also returns a walk. In all searches, the state records whether the last edge is into the node reached.

For Condition~1, start in $Y$, do not use edges out of nodes in $X$, and continue through nodes of $W$ only if they are colliders and through nodes of $X\cup Y$ only if they are not. The condition fails if the search reaches $Z$.

For Condition~2, start in $Y$ and follow directed edges backwards, without continuing from nodes in $X$. The state records whether the last node in $R$ before the node reached is in $Z$. The condition fails if the search reaches a node of $X$ in this state.

For the tied nodes, start in $Y$ and extend walks without colliders. The state records whether a node of $W$ has been reached before, and whether a node of $X$ and a node of $Z$ have been visited since the last node of $W$. Before the first node of $W$ is reached, nodes of $X$ are not visited. A new node of $W$ is accepted if no node of $X$ has been visited since the last node of $W$ or if a node of $Z$ has been visited as well. The accepted nodes are the nodes that are tied to $Y$. If the last edge is out of an accepted node, this node has a tie that starts with an edge out of it.

For Condition~3, start in $X$ with an edge into the first node and continue only through nodes outside $R$. The condition fails if the search reaches a node of $Y$, if it reaches a tied node by an edge out of this node, or if it reaches a node of $W$ by an edge into this node and the node has a tie that starts with an edge out of it.

For the linked nodes, we use Lemma~\ref{lem:link}. Start in $Z$ and continue through nodes of $W$ only if they are colliders and through nodes of $X\cup Y$ only if they are not. A node of $W$ is linked to $Z$ if the search reaches it by an edge into it. For Condition~4, start in $X\cup Y$ and continue only through colliders in $W\cup Z$ and through nodes outside $R$. The state records whether an inner node of the walk is in $Z$ or is linked to $Z$. The condition fails if the search reaches a tied node after visiting such an inner node, or if it reaches a node that is both tied and linked by an edge into it.

%% file: references_preprint.bib
@article{freni2026front,
  author = {Freni, F. and Henckel, L. and Weichwald, S.},
  title = {Necessary and sufficient graphical conditions for front-door identification of interventional distributions},
  journal = {arXiv:2612.17270v1},
  year = {2026}}

@article{freni2026verify,
  author = {Freni, F. and Henckel, L. and Weichwald, S.},
  title = {Verifying formulas for interventional distributions},
  journal = {arXiv:2607.13883v1},
  year = {2026}}

@article{guo2026,
  author = {Guo, A. and Liu, L. and Benkeser, D. and Nabi, R.},
  title = {Causal inference with the napkin graph},
  journal = {arXiv:2512.19861v2},
  year = {2026}}

@article{helske2021,
  author = {Helske, J. and Tikka, S. and Karvanen, J.},
  title = {Estimation of causal effects with small data in the presence of trapdoor variables},
  journal = {Journal of the Royal Statistical Society: Series A},
  volume = {184},
  pages = {1030--1051},
  year = {2021}}

@inproceedings{huang2006,
  author = {Huang, Y. and Valtorta, M.},
  title = {Pearl's calculus of intervention is complete},
  booktitle = {Proceedings of the 22nd Conference on Uncertainty in Artificial Intelligence},
  pages = {217--224},
  publisher = {AUAI Press},
  address = {Arlington, Virginia},
  year = {2006}}

@inproceedings{jung2020,
  author = {Jung, Y. and Tian, J. and Bareinboim, E.},
  title = {Estimating causal effects using weighting-based estimators},
  booktitle = {Proceedings of the 34th AAAI Conference on Artificial Intelligence},
  pages = {10186--10193},
  publisher = {AAAI Press},
  address = {Palo Alto, California},
  year = {2020}}

@article{pearl1995,
  author = {Pearl, J.},
  title = {Causal diagrams for empirical research},
  journal = {Biometrika},
  volume = {82},
  pages = {669--688},
  year = {1995}}

@book{pearl2018,
  author = {Pearl, J. and Mackenzie, D.},
  title = {The Book of Why: The New Science of Cause and Effect},
  publisher = {Basic Books},
  address = {New York},
  year = {2018}}

@article{perkovic2018,
  author = {Perkovi\'c, E. and Textor, J. and Kalisch, M. and Maathuis, M. H.},
  title = {Complete graphical characterization and construction of adjustment sets in {M}arkov equivalence classes of ancestral graphs},
  journal = {Journal of Machine Learning Research},
  volume = {18},
  number = {220},
  pages = {1--62},
  year = {2018}}

@article{richardson2003,
  author = {Richardson, T.},
  title = {Markov properties for acyclic directed mixed graphs},
  journal = {Scandinavian Journal of Statistics},
  volume = {30},
  pages = {145--157},
  year = {2003}}

@article{richardson2023,
  author = {Richardson, T. S. and Evans, R. J. and Robins, J. M. and Shpitser, I.},
  title = {Nested {M}arkov properties for acyclic directed mixed graphs},
  journal = {Annals of Statistics},
  volume = {51},
  pages = {334--361},
  year = {2023}}

@inproceedings{shpitser2006,
  author = {Shpitser, I. and Pearl, J.},
  title = {Identification of joint interventional distributions in recursive semi-{M}arkovian causal models},
  booktitle = {Proceedings of the 21st National Conference on Artificial Intelligence},
  pages = {1219--1226},
  publisher = {AAAI Press},
  address = {Palo Alto, California},
  year = {2006}}

@inproceedings{shpitser2010,
  author = {Shpitser, I. and VanderWeele, T. J. and Robins, J. M.},
  title = {On the validity of covariate adjustment for estimating causal effects},
  booktitle = {Proceedings of the 26th Conference on Uncertainty in Artificial Intelligence},
  pages = {527--536},
  publisher = {AUAI Press},
  address = {Corvallis, Oregon},
  year = {2010}}

@article{smucler2022,
  author = {Smucler, E. and Sapienza, F. and Rotnitzky, A.},
  title = {Efficient adjustment sets in causal graphical models with hidden variables},
  journal = {Biometrika},
  volume = {109},
  pages = {49--65},
  year = {2022}}

@inproceedings{tian2002,
  author = {Tian, J. and Pearl, J.},
  title = {A general identification condition for causal effects},
  booktitle = {Proceedings of the 18th National Conference on Artificial Intelligence},
  pages = {567--573},
  publisher = {AAAI Press},
  address = {Menlo Park, California},
  year = {2002}}

@article{vanderzander2019,
  author = {{van der Zander}, B. and Li\'skiewicz, M. and Textor, J.},
  title = {Separators and adjustment sets in causal graphs: Complete criteria and an algorithmic framework},
  journal = {Artificial Intelligence},
  volume = {270},
  pages = {1--40},
  year = {2019}}

@inproceedings{verma1990,
  author = {Verma, T. and Pearl, J.},
  title = {Equivalence and synthesis of causal models},
  booktitle = {Proceedings of the 6th Conference on Uncertainty in Artificial Intelligence},
  pages = {255--270},
  publisher = {Elsevier},
  address = {New York},
  year = {1990}}

@article{bhattacharya2022,
  author = {Bhattacharya, R. and Nabi, R. and Shpitser, I.},
  title = {Semiparametric inference for causal effects in graphical models with hidden variables},
  journal = {Journal of Machine Learning Research},
  volume = {23},
  number = {295},
  pages = {1--76},
  year = {2022}}

@inproceedings{jung2021,
  author = {Jung, Y. and Tian, J. and Bareinboim, E.},
  title = {Estimating identifiable causal effects through double machine learning},
  booktitle = {Proceedings of the 35th AAAI Conference on Artificial Intelligence},
  pages = {12113--12122},
  publisher = {AAAI Press},
  address = {Palo Alto, California},
  year = {2021}}

@article{henckel2022,
  author = {Henckel, L. and Perkovi\'c, E. and Maathuis, M. H.},
  title = {Graphical criteria for efficient total effect estimation via adjustment in causal linear models},
  journal = {Journal of the Royal Statistical Society: Series B},
  volume = {84},
  pages = {579--599},
  year = {2022}}

@inproceedings{tian2002testable,
  author = {Tian, J. and Pearl, J.},
  title = {On the testable implications of causal models with hidden variables},
  booktitle = {Proceedings of the 18th Conference on Uncertainty in Artificial Intelligence},
  pages = {519--527},
  publisher = {Morgan Kaufmann},
  address = {San Francisco, California},
  year = {2002}}

@article{tikka2026,
  author = {Tikka, S.},
  title = {Validating identifying functionals across causal diagrams},
  journal = {arXiv:2612.07232v1},
  year = {2026}}

@article{vanderzander2026,
  author = {{van der Zander}, B. and Mohammadi, E. and Li\'skiewicz, M.},
  title = {Minimal front-door adjustment sets: Fast algorithms for a generalized complete criterion},
  journal = {arXiv:2612.29405v1},
  year = {2026}}
